\documentclass[11pt,a4paper]{article}
\usepackage[margin=26mm]{geometry}
\usepackage{lmodern,microtype,amsmath,amssymb,amsthm,mathtools}
\usepackage[T1]{fontenc}
\usepackage{fancyhdr,booktabs,tikz}
\usepackage{authblk}
\usetikzlibrary{arrows.meta,positioning}
\fancypagestyle{plain}{\fancyhf{}\fancyfoot[C]{\small\thepage}}
\makeatletter
\renewcommand{\maketitle}{%
  \thispagestyle{plain}
  \begin{center}
  {\LARGE\bfseries\@title\par}
  \ifx\@author\@empty\else\medskip{\large\@author\par}\fi
  \end{center}\vspace{.3em}}
\makeatother
\usepackage[hidelinks]{hyperref}
\hypersetup{pdftitle={Sharp reverse entropy power inequalities and linear stability on the line}}
\allowdisplaybreaks[2]

\newtheorem{theorem}{Theorem}[section]
\newtheorem{lemma}[theorem]{Lemma}
\newtheorem{proposition}[theorem]{Proposition}
\newtheorem{corollary}[theorem]{Corollary}
\theoremstyle{remark}\newtheorem{remark}[theorem]{Remark}
\newcommand{\R}{\mathbb R}
\newcommand{\E}{\mathbb E}
\newcommand{\PP}{\mathbb P}
\newcommand{\calE}{\mathcal E}
\newcommand{\ind}{\mathbf 1}
\newcommand{\e}{\mathrm e}
\newcommand{\dd}{\,\mathrm d}
\newcommand{\TV}{\operatorname{TV}}
\newcommand{\Law}{\mathcal L}
\newcommand{\Exp}{\operatorname{Exp}}
\newcommand{\Cov}{\operatorname{Cov}}
\newcommand{\Var}{\operatorname{Var}}
\newcommand{\J}{J}
\newcommand{\KL}{D_{\mathrm{KL}}}

\title{Sharp reverse entropy power inequalities\\and linear stability on the line}

\author[1]{Vu Khac Ky}
\author[2]{Anh Dang}
\affil[1]{School of Applied Mathematics and Informatics, Hanoi University of Science and Technology}
\affil[2]{Independent researcher}
\date{}
\begin{document}
\maketitle
\begingroup
\renewcommand\thefootnote{}
\footnotetext{\textsuperscript{1}Email: \texttt{vukhacky@gmail.com}}
\footnotetext{\textsuperscript{2}Email: \texttt{dnhatanh@gmail.com}}
\addtocounter{footnote}{-2}
\endgroup

\setcounter{footnote}{0}

\begin{abstract}
Let $X$ and $Y$ be independent copies of a real random variable with a log-concave density. We prove that $h(X+Y)-h(X)\le\gamma$, where $\gamma$ is Euler's constant, with equality precisely for affine images of a one-sided exponential law, and that the total variation distance to this family is at most $28/[25(2\gamma-1)]$ times the deficit. For $X-Y$, we bound the same distance by $30$ times the Gini deficit $h(X)-1-\log\E|X-Y|$, which is at most $\log 2+h(X)-h(X-Y)$. The linear exponent is sharp in each bound, while the largest deficit at total variation distance $r$ from the exponential family is asymptotic to $r\log(1/r)$ for either sign. For the sum, we condition on $\min(X,Y)$, compare opposite branches at a mode by quantile transport, and determine the minimum gluing remainder at every mass split. For the difference, we recover the orientation from superlevel intervals of a function of the quantile density.
\end{abstract}

\section{Introduction}

How much can the entropy of a log-concave random variable increase when we add an independent copy? The entropy power inequality of Shannon and Stam~\cite{Shannon48,Stam59} gives the minimum. For independent copies $X,Y$ on the line it yields
\[
 h(X+Y)-h(X)\ge \tfrac12\log 2,
\]
with equality for a Gaussian law. At the other extreme, the unit exponential achieves an increment of $\gamma$ (Euler's constant) for the sum, since the sum of two independent copies has density $x\e^{-x}$ on $(0,\infty)$ and entropy $1+\gamma$, while their difference has the Laplace density $\e^{-|x|}/2$ and entropy $1+\log 2$. We show that this single exponential law maximizes both increments simultaneously, and we determine how close a log-concave input must lie to an affine exponential when either increment is nearly maximal.

Throughout, $X,Y$ are independent with a common nondegenerate log-concave density $f$ on $\R$, unless otherwise specified. We use natural logarithms and write $h(X)=h(f)=-\int f\log f$. Define
\[
 \delta_+(f)=\gamma+h(X)-h(X+Y),\qquad
 \delta_-(f)=\log 2+h(X)-h(X-Y).
\]
Let $\calE$ consist of the densities of $aE+b$, where $E\sim\Exp(1)$, $a\ne0$ and $b\in\R$. We identify an absolutely continuous law with its density and put
\[
 t(f)=\inf_{k\in\calE}\TV(f,k),\qquad \TV(f,k)=\tfrac12\int_{\R}|f-k|.
\]
Reflection preserves both increments, so the approximation must allow both signs of $a$.

\begin{theorem}[Linear stability for the sum and the difference]\label{main}
For every such density $f$,
\begin{align}
 t(f)&\le \frac{28}{25(2\gamma-1)}\,\delta_+(f),\label{linear}\\
 t(f)&\le 30\,\epsilon(f)\le 30\,\delta_-(f),
 \qquad \epsilon(f)=h(X)-1-\log\E|X-Y|.\label{target}
\end{align}
Each of $\delta_+$, $\epsilon$ and $\delta_-$ vanishes exactly on $\calE$. In each bound on $t(f)$ the power one is optimal, even among decreasing densities on a half-line.
\end{theorem}

Theorem~\ref{main} covers all nondegenerate log-concave densities, including those with bounded support, boundary modes, or flat intervals of maxima, and every quantity appearing in~\eqref{linear} and~\eqref{target} is affine invariant. Rewritten in terms of the entropy power $N(X)=(2\pi\e)^{-1}\exp(2h(X))$, the sharp upper bounds read $N(X+Y)\le\e^{2\gamma}N(X)$ and $N(X-Y)\le4N(X)$. In~\eqref{linear}, the best universal coefficient multiplying $\delta_+$ lies between $3.65614$ (attained by the uniform law on an interval, see Lemma~\ref{universalTV}) and $7.25242$, while determining the exact optimal constants in~\eqref{linear} and~\eqref{target} remains open.

In the reverse direction, how large can a deficit be at a prescribed total variation distance from $\calE$? While flattening the unit exponential on a short interval near its mode makes all three deficits asymptotic to $t(f)$, truncating its far tail introduces a logarithmic factor.

\begin{theorem}[Reverse modulus]\label{modthm}
For each sign, as $r\downarrow0$,
\[
 \sup_{\substack{f\ \text{log-concave on}\ \R\\ t(f)\le r}}
 \delta_\pm(f)\ \sim\ r\log(1/r).
\]
More precisely, $\delta_\pm(f)\le t(f)\log(1/t(f))+O(t(f))$ uniformly as $t(f)\downarrow0$.
\end{theorem}

The methods developed for Theorem~\ref{main} also yield several related results organized around the sum and difference decompositions. For the sum, splitting a density at a mode into left and right branches $a$ and $b$ of masses $p\le q=1-p$, we determine in Section~\ref{profile} (Theorem~\ref{prof:main}) the exact minimum of the gluing remainder $G(p;a,b)=\delta_+(f_{p;a,b})-p^2\delta_+(a)-q^2\delta_+(b)$ at every mass split; the unique minimizing pair switches at a single threshold $p_*\in(0.3535145505,0.3535145506)$ from the uniform-exponential pair $(u,e)$ for $p<p_*$ to the uniform pair $(u,u)$ for $p>p_*$. The same branch analysis gives a sharp quadratic refinement of the affine bound on $h(X+Y)-h(X)$ in terms of the Gini mean difference of the information content $V_f(X)=\log(\|f\|_\infty/f(X))$ (Theorem~\ref{gini}), and extends~\eqref{linear} with the same dimension-free coefficient $28/[25(2\gamma-1)]$ to invertible affine images of log-concave product laws in $\R^d$ (Corollary~\ref{product}). For the difference, combining~\eqref{target} with the Gini-to-variance comparison for log-concave laws yields linear total variation stability for the minimum entropy at fixed variance (Corollary~\ref{variance}).

\subsection{The entropy bounds in context}

In dimension $d$, the conjectured sharp upper bound for $h(X+Y)-h(X)$ is $d\gamma$. Li~\cite[Sec.~3.1]{Li18} attributes this extremal problem to Abbe, and Huang, Slomka, Tkocz, and Vritsiou~\cite[Sec.~6]{HSTV} identify the product exponential candidate while connecting the problem to covering convex bodies. Mergen~\cite[p.~3 and reference~12]{Mergen26} also notes an announcement by L\'opez-Alfonso of the one-dimensional sum bound. Theorem~\ref{main} establishes the sharp scalar inequality together with an explicit linear stability estimate, and Corollary~\ref{product} shows that the same stability coefficient carries over without dimension dependence to all affine images of product laws.

The choice of a common law matters. Bobkov and Madiman~\cite{BMReverse} obtain a reverse entropy power inequality after separate volume-preserving transformations of the summands. For equal marginals, the maximum over all couplings in the scalar problem of Cover and Zhang~\cite{CoverZhang94} gives the upper bound $\log 2$ for the increment. Madiman, Melbourne and Xu~\cite[Corollary~3.38]{MMX} give the corresponding bound $d\log 2$. For independent copies, Fu and Li~\cite[Theorem~4.4]{FuLiWeighted} improve it to $d(\log2-0.0386061)$. Their earlier work~\cite[Conjecture~1.1 and Lemma~3.8]{FuLi} treats min-entropy and also gives $h(g*g)\le1+\gamma$ for a decreasing log-concave density $g$ of height one. Since $h(g)$ ranges from zero to one under this normalization, the bound on the output leaves a gap of $1-h(g)$ in the desired increment estimate.

The difference problem connects directly to the Ruzsa divergence of Madiman and Kontoyiannis~\cite{MK}, which reduces to $h(X-Y)-h(X)$ for independent copies. Han, Zhan, Zhou, and Zhu~\cite{Han} establish sharp weighted entropy inequalities, classify the equality cases, and ask how the Shannon deficit controls the potential and its support; Fu and Li~\cite[Theorem~5.5]{FuLiWeighted} also treat differences of distinct log-concave inputs. Here we control the input distribution in total variation for two equally weighted scalar copies through the stronger Gini deficit $\epsilon(f)$ involving $d_X=\E|X-Y|$. Writing $L_d(x)=\e^{-|x|/d}/(2d)$ for the centered Laplace density of mean absolute value $d$ and integrating $-\log L_{d_X}$ against the law of $X-Y$ yields the decomposition
\begin{equation}\label{lap}
 \delta_-(f)=\epsilon(f)+\KL(\Law(X-Y)\Vert L_{d_X}).
\end{equation}
In a study of the reverse entropy power inequality for general independent summands, Mergen~\cite[pp.~6--7]{Mergen26} records the bound $\epsilon(f)\ge0$ with a remainder involving the collision probability. Bounding $t(f)$ directly in terms of $\epsilon(f)$ strengthens stability for $\delta_-(f)$ and yields linear stability for the minimum entropy at fixed variance (Corollary~\ref{variance}).

\subsection{Strategy and structure of the proof}

For the sum, the core obstacle is retaining the input entropy $h(f)$ when comparing $f$ with its self-convolution $f*f$. Direct bounds on $h(f*f)$ under height normalization, such as $h(g*g)\le 1+\gamma$ for a decreasing density $g$ of height one, lose a gap of $1-h(g)$ because they do not track how far $g$ sits from the exponential endpoint. To keep both entropies coupled, we condition on $U=\min(X,Y)$ in Section~\ref{minimum}. The excess above $U$ follows a residual law $g_U$, and a probability-integral cancellation expresses the deficit $\delta_+(f)$ as a weighted average of the hazard gap $1-c(g_x)$ and the scale-invariant branch functional $S(g_x)=1-(1-\gamma)c(g_x)-\KL(g_x\Vert g_x*g_x)$ (Proposition~\ref{res}).

When a density has mass on both sides of a mode, its self-convolution mixes the two branches. Replacing one branch by a uniform density produces a decreasing branch with a flat plateau $T_dg$ of mass $d$ at the origin. We therefore first establish the plateau estimate $S(T_dg)\ge \frac{9}{25}d(1-d)c(g)$ (Theorem~\ref{plateau}) in a self-contained proof across Subsections~\ref{width}--\ref{positive}. To pass from arbitrary branches to a one-parameter family, we replace the convex potential $V=-\log g$ by its sublevel-length function, or \emph{width}, $L(v)=|\{x:V(x)\le v\}|$. In width coordinates, both the branch entropy $c_L$ and the plateau operator $T_d$ become affine, so every normalized branch is a Choquet mixture of truncated exponentials $g_t$. A Jensen upper bound $D_0(g)\ge \KL(g\Vert g*g)$ turns out to be strictly convex in $L$ (Theorem~\ref{width-thm:concavity}) with a quantitative curvature term in the entropy direction (Corollary~\ref{width-strengthened}), and strictly convex in the entropy parameter $c_t$ along the truncated exponential family (Theorem~\ref{canon-thm:canonical}). Combining these two convexities reduces Theorem~\ref{plateau} to a single explicit integral for the exponential plateau $T_de$ (Proposition~\ref{integral}) and also yields a quadratic refinement at $d=0$ (Lemma~\ref{chord0}).

Section~\ref{sum-stability} then builds linear stability for the sum in a single forward pass. On a half-line, the residual representation bounds the dispersion of the log hazard rate, and Subsection~\ref{haz} converts this dispersion bound into linear total variation stability for decreasing branches (Proposition~\ref{improved}). To handle two-sided densities, Subsection~\ref{rectangle} proves the modal rectangle inequality (Theorem~\ref{rect-thm:rectangle}) by interpolating the left and right branches independently from the uniform law via quantile transport; the mixed second derivative of the output entropy has a negative sign driven by a conditional covariance. Combining this transport inequality with the plateau identity from Section~\ref{minimum} completes the proof of~\eqref{linear} in Subsection~\ref{global}, while Subsection~\ref{extensions} records the information-content inequality (Theorem~\ref{gini}) and the product-law extension (Corollary~\ref{product}).

Section~\ref{diff} proves the difference bound~\eqref{target} almost independently of the sum analysis, using only the elementary endpoint estimate of Lemma~\ref{easy}. Writing $F_X$ for the distribution function, we study $z(u)=u(1-u)/f(F_X^{-1}(u))$ on $(0,1)$, which reduces to $u$ or $1-u$ for the two exponential orientations. Near equality, the value distribution of $z$ is nearly uniform, and a single level-set inequality (Lemma~\ref{excess}) simultaneously bounds both the number of superlevel intervals of $z$ and their distance from the endpoints of $(0,1)$, allowing us to recover the orientation and the input density. Section~\ref{sharp} then establishes optimality of the linear exponent for all inequalities and proves the reverse modulus (Theorem~\ref{modthm}). Finally, Section~\ref{profile} sharpens the gluing analysis of Subsection~\ref{global} to determine the exact minimum remainder $G(p;a,b)$ and its unique phase transition (Theorem~\ref{prof:main}), while Appendix~\ref{constants} collects the elementary interval enclosures used for the numerical constants and the threshold $p_*$.

\begin{figure}[!tbp]
\centering
\begin{tikzpicture}[
  box/.style={draw=black!80, rounded corners=2pt, align=center, font=\footnotesize,
              minimum height=10mm, inner sep=4pt, fill=black!3},
  sidebox/.style={draw=black!65, rounded corners=2pt, align=center, font=\footnotesize,
                  minimum height=9mm, inner sep=4pt, fill=white},
  arr/.style={-{Stealth[length=2.2mm]}, thick, black!80},
  darr/.style={-{Stealth[length=2.0mm]}, dashed, black!65}
]
\node[box, text width=3.2cm] (s2) at (0, 1.75)
  {\textbf{Sec.~\ref{minimum}}\\Residual laws \&\\Plateau est.\ (Thm.~\ref{plateau})};
\node[box, text width=3.6cm] (s3) at (4.35, 1.75)
  {\textbf{Sec.~\ref{sum-stability} (3.1--3.3)}\\Half-line, Transport \&\\Sum stability~\eqref{linear}};
\node[sidebox, text width=3.5cm] (s34) at (9.05, 3.05)
  {\textbf{Subsec.~\ref{extensions}}\\Gini info (Thm.~\ref{gini})\\Products (Cor.~\ref{product})};
\node[box, text width=3.5cm] (s6) at (9.05, 1.25)
  {\textbf{Sec.~\ref{profile}}\\Sharp gluing profile\\\& $p_*$ (Thm.~\ref{prof:main})};

\node[box, text width=3.8cm] (s4) at (4.35, -0.75)
  {\textbf{Sec.~\ref{diff}}\\Quantile level sets \&\\Diff.\ stability~\eqref{target}, Cor.~\ref{variance}};
\node[box, text width=3.5cm] (s5) at (9.05, -0.75)
  {\textbf{Sec.~\ref{sharp}}\\Sharpness \& Reverse\\modulus (Thm.~\ref{modthm})};
\node[sidebox, text width=3.2cm] (app) at (0, -0.75)
  {\textbf{Appendix~\ref{constants}}\\Interval enclosures\\\& threshold check};

\draw[arr] (s2) -- (s3);
\draw[arr] (s3.east) -- ++(0.35,0) |- (s34.west);
\draw[arr] (s3.east) -- ++(0.35,0) |- (s6.west);
\draw[darr] (s3.south) -- node[right, font=\scriptsize] {Lemma~\ref{easy} only} (s4.north);
\draw[darr] (s4.east) -- (s5.west);
\draw[darr] (s3.south east) -- (s5.north west);
\draw[darr] (app.north) -- (s2.south);
\end{tikzpicture}
\caption{Logical dependency structure of the paper. Solid arrows indicate primary structural dependencies; dashed arrows mark localized inputs (such as Lemma~\ref{easy} for Section~\ref{diff} and elementary numerical enclosures from Appendix~\ref{constants}).}\label{fig:deps}
\end{figure}
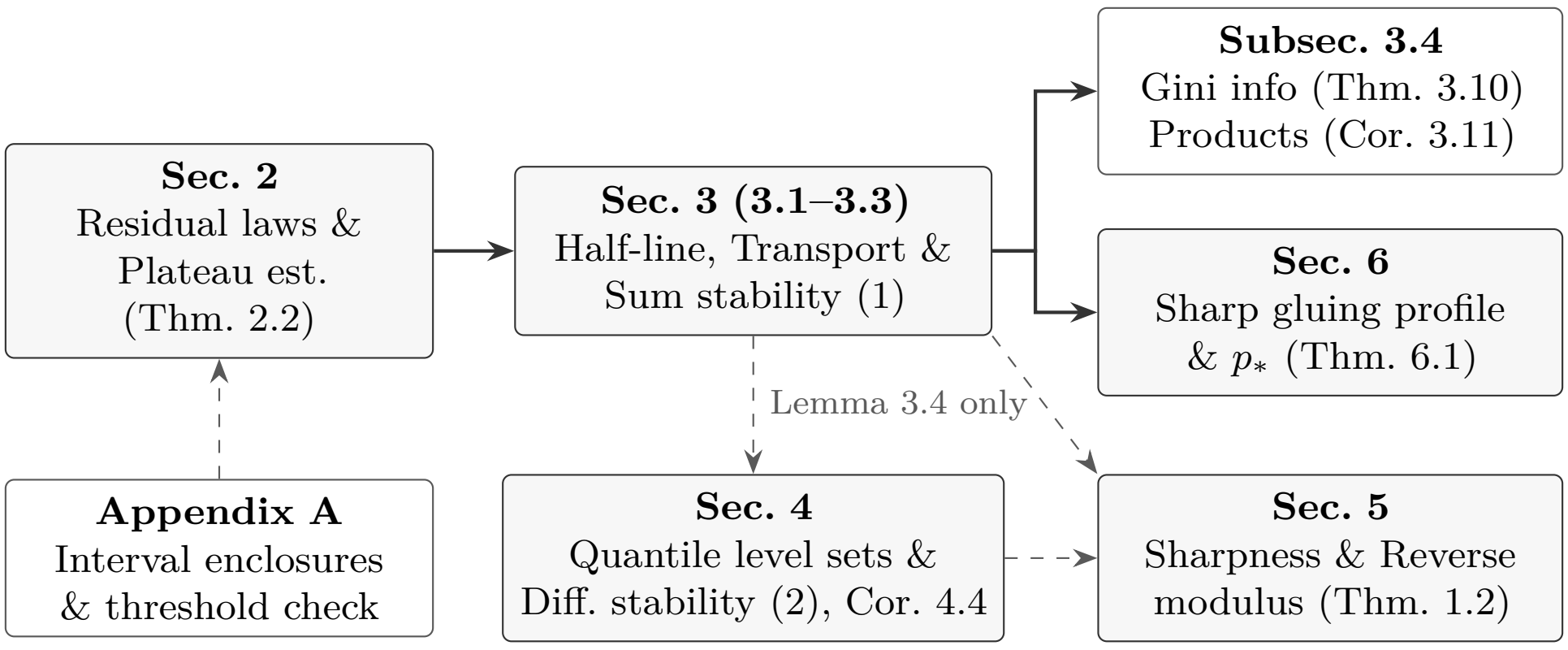

Figure~\ref{fig:deps} summarizes the logical dependencies across sections; in particular, the difference analysis in Section~\ref{diff} relies on the sum proof only through the elementary endpoint estimate of Lemma~\ref{easy}.

\begin{table}[ht]
\centering
\small
\caption{Summary of global notation and section-specific coordinates.}\label{tab:notation}
\begin{tabular}{@{}lp{8.6cm}l@{}}
\toprule
Symbol & Meaning & Scope \\
\midrule
$h(X)$, $\KL(\cdot\Vert\cdot)$ & Differential entropy (natural log) and relative entropy & Global \\
$\delta_+(f)$, $\delta_-(f)$ & Sum deficit $\gamma+h(X)-h(X+Y)$ and difference deficit $\log 2+h(X)-h(X-Y)$ & Global \\
$\epsilon(f)$, $d_X$ & Gini deficit $h(X)-1-\log d_X$ with $d_X=\E|X-Y|$ & Global \\
$\calE$, $t(f)$ & Affine one-sided exponential family and $\inf_{k\in\calE}\TV(f,k)$ & Global \\
$u$, $e$, $T_d g$ & Uniform $\ind_{[0,1]}$, unit exponential $\e^{-x}\ind_{x\ge0}$, plateau insertion of mass $d$ & Global \\
$c(g)$, $S(g)$, $\kappa$ & $h(g)+\log g(0+)$, $1-(1-\gamma)c(g)-\KL(g\Vert g*g)$, and $2\gamma-1$ & Secs.~\ref{minimum}--\ref{profile} \\
$L(v)$, $D_0(g)$, $\Phi(L)$ & Sublevel width $|\{V\le v\}|$, Jensen upper bound on $\KL(g\Vert g*g)$, and $-D_0(g)$ & Secs.~\ref{minimum},~\ref{profile} \\
$Q$, $\lambda$, $\ell(t)$, $I(g)$ & Survival function, hazard rate, log-hazard in $H=-\log Q$, hazard dispersion & Sec.~\ref{sum-stability} \\
$f_{p;a,b}$, $G(p;a,b)$ & Two-sided density at mode with masses $(p,q)$, gluing remainder & Secs.~\ref{sum-stability},~\ref{profile} \\
$\mathsf{Q}$, $\rho(u)$, $z(u)$ & Quantile function $F_X^{-1}$, quantile density $f(\mathsf{Q}(u))$, ratio $u(1-u)/\rho(u)$ & Sec.~\ref{diff} \\
\bottomrule
\end{tabular}
\end{table}

\section{Residual laws and the plateau estimate}\label{minimum}

\subsection{Residual laws and plateau insertion}\label{res-setup}
In the proof for the sum, we abbreviate
\[
 J(f)=h(f*f)-h(f),\qquad \delta(f)=\delta_+(f)=\gamma-J(f),\qquad \kappa=2\gamma-1.
\]
Write $U=\min(X,Y)$ and $W=X+Y$. The two events $U=x$ and $U\ge x$ give a useful pair of conditional laws. In the first, one observation is fixed at $x$ and the other exceeds it. In the second, both observations exceed $x$ independently. To compare them, let $Q(x)=\PP(X\ge x)$ and write
\[
 g_x(z)=\frac{f(x+z)}{Q(x)}\ind_{\{z\ge0\}},\qquad
 \lambda(x)=g_x(0+)=\frac{f(x)}{Q(x)}
\]
for $x$ in the support interior. The density $g_x$ describes the excess above $x$ and $\lambda$ is the hazard rate. For a density $g$ on the half-line with positive finite right limit at zero, define
\[
 c(g)=h(g)+\log g(0+),\qquad
 S(g)=1-(1-\gamma)c(g)-\KL(g\Vert g*g).
\]
Both quantities are invariant under dilation. The value $g_x(0+)$ need not be the maximum of $g_x$. Write $c_x=c(g_x)$ and $D_x=\KL(g_x\Vert g_x*g_x)$.

\begin{proposition}[Residual laws]\label{res}
For a log-concave density $f$ on the line,
\begin{align}
 J(f)&=\E\left[D_U-\tfrac12(1-c_U)\right],\label{orderj}\\
 \delta(f)&=\int_{\R} f(x)Q(x)\big[\kappa(1-c_x)+2S(g_x)\big]\dd x.\label{tail}
\end{align}
The identities also hold for densities positive on an interval whenever the logarithms below are integrable, taking $g_x(0)=f(x)/Q(x)$ at Lebesgue points.
\end{proposition}

\begin{proof}
We first record the probability-integral cancellation that allows us to condition on a random threshold. For any real random variable $A$ and random vector $B$ admitting a joint density,
\begin{equation}\label{MIid}
 I(A;B)=\int \KL\big(\Law(B\mid A=x)\,\Vert\,\Law(B\mid A\ge x)\big)\dd P_A(x).
\end{equation}
To verify~\eqref{MIid}, observe that at $B=b$ the ratio of the density given $A\ge x$ to the marginal density is $\PP(A\ge x\mid B=b)/\PP(A\ge x)$. Evaluated at $(x,b)=(A,B)$, both the numerator and the denominator are uniform on $(0,1)$ by the conditional and unconditional probability integral transforms, so their logarithms are integrable and share the same expectation. Inserting this ratio into the definition of mutual information therefore leaves the integral unchanged, even when it is infinite; this mechanism is related to the hazard representation of entropy reviewed in~\cite{Park}.

Applying~\eqref{MIid} to $(U,W)$ gives $I(U;W)=\E D_U$, because the shifted sum $W-2x$ has conditional density $g_x$ given $U=x$ and $g_x*g_x$ given $U\ge x$. To compute $h(W\mid U)$, set $Z=|X-Y|$. Since $Q(U)$ is distributed as the maximum of two independent uniform variables on $(0,1)$, we have $\E\log Q(U)=-1/2$, which gives
\[
 \E h(g_U)=-\E\log f(U+Z)-\tfrac12,\qquad
 \E c_U=\E[\log f(U)-\log f(U+Z)].
\]
Because the ordered pair $(U,U+Z)$ is simply $(X,Y)$ arranged in increasing order, it follows that
\[
 h(W\mid U)=\E h(g_U)=h(f)+\tfrac12(\E c_U-1),
\]
establishing~\eqref{orderj}. Substituting the density $2fQ$ of $U$ together with the definition of $S$ immediately yields~\eqref{tail}. Finally, all terms are integrable in the log-concave setting, because both $f$ and $f*f$ are bounded with exponential tails, so their absolute log-densities have finite expectations, and the two uniform transforms in~\eqref{MIid} supply the remaining integrability.
\end{proof}

The same conditioning works for more summands. For $n\ge2$ put $U_n=\min_i X_i$, $W_n=\sum_i X_i$ and $J_n(f)=h(W_n)-h(f)$, with $J_1=0$. For independent copies,
\begin{equation}\label{many}
 J_n(f)=\E\left[J_{n-1}(g_{U_n})+
 \KL\big(g_{U_n}^{*(n-1)}\Vert g_{U_n}^{*n}\big)
 +\frac{c_{U_n}-1}{n}\right].
\end{equation}
To see this, condition on the minimum $U_n$ and its index. The remaining $n-1$ observations are independent draws from the residual law $g_{U_n}$, so $W_n-nx$ has density $g_x^{*(n-1)}$ given $U_n=x$ and $g_x^{*n}$ given $U_n\ge x$. Using $\E\log Q(U_n)=-1/n$ and summing the log-densities of the ordered observations yields $\E h(g_{U_n})=h(f)+(\E c_{U_n}-1)/n$, after which~\eqref{MIid} applied to $(U_n,W_n)$ gives~\eqref{many}. Integrability follows because conditioning on all but one summand gives $h(g_x^{*(n-1)})\ge h(g_x)$, while the Gaussian entropy bound together with the finite second moment of $W_n-nU_n$ provides an integrable upper bound. For a unit exponential, the divergence in~\eqref{many} evaluates to $\log(n-1)-\psi(n-1)$, where $\psi=(\log\Gamma)'$; extending our proof inductively to $n\ge 3$ would require a matching comparison between consecutive convolution powers.

Once a density decreases from its mode, every residual law also decreases. We can therefore use \eqref{tail} on this entire class if we control $S$ there. A more precise estimate will be needed when the second side of the mode is present.

\begin{figure}[!tbp]
\centering
\begin{tikzpicture}[scale=0.90]
\begin{scope}[xshift=0cm]
  \draw[-{Stealth[length=2mm]}, black!80] (-0.2,0) -- (5.0,0) node[right, font=\footnotesize] {$x$};
  \draw[-{Stealth[length=2mm]}, black!80] (0,-0.2) -- (0,2.5) node[above, font=\footnotesize] {density};
  \fill[black!10] (0,0) rectangle (1.3,1.8);
  \draw[dashed, thick, black!55, domain=0:4.4, smooth, samples=40]
    plot (\x, {1.8*exp(-0.55*\x - 0.08*\x*\x)});
  \draw[very thick, black] (0,1.8) -- (1.3,1.8);
  \draw[very thick, black, domain=1.3:4.7, smooth, samples=40]
    plot (\x, {1.8*exp(-0.55*(\x-1.3)/0.72 - 0.08*((\x-1.3)/0.72)^2)});
  \draw[dotted, black!60] (1.3,0) -- (1.3,1.8);
  \node[below, font=\footnotesize] at (1.3,0) {$d$};
  \node[below, font=\footnotesize] at (0,0) {$0$};
  \node[left, font=\footnotesize] at (0,1.8) {$1$};
  \node[font=\footnotesize, black!75] at (0.65,0.9) {mass $d$};
  \node[font=\footnotesize, right] at (2.4,1.35) {$T_d g$};
  \node[font=\footnotesize, black!60, below left] at (2.05,0.75) {$g$};
  \node[font=\footnotesize\bfseries] at (2.3,-0.65) {(a) Plateau insertion $T_d g$};
\end{scope}

\begin{scope}[xshift=8.5cm]
  \draw[-{Stealth[length=2mm]}, black!80] (-2.6,0) -- (3.6,0) node[right, font=\footnotesize] {$x$};
  \draw[-{Stealth[length=2mm]}, black!80] (0,-0.2) -- (0,2.5) node[above, font=\footnotesize] {density};
  \fill[black!10] (-0.95,0) rectangle (0,1.8);
  \draw[dashed, thick, black!60] (-0.95,0) -- (-0.95,1.8) -- (0,1.8);
  \draw[very thick, black, domain=-2.3:0, smooth, samples=35]
    plot (\x, {1.8*exp(1.15*\x - 0.25*\x*\x)});
  \draw[very thick, black, domain=0:3.3, smooth, samples=40]
    plot (\x, {1.8*exp(-0.7*\x - 0.06*\x*\x)});
  \node[below, font=\footnotesize] at (-0.95,0) {$-p$};
  \node[below, font=\footnotesize] at (0,0) {$0$};
  \node[above right, font=\footnotesize] at (0,1.82) {$1$};
  \node[font=\footnotesize, left] at (-1.15,1.15) {$a(-x/p)$};
  \node[font=\footnotesize, right] at (1.1,1.15) {$b(x/q)$};
  \node[font=\scriptsize, black!75] at (-0.47,0.55) {$u$};
  \node[font=\footnotesize\bfseries] at (0.5,-0.65) {(b) Two-sided density $f_{p;a,b}$};
\end{scope}
\end{tikzpicture}
\caption{Geometric normalization of branches. (a)~Inserting a flat plateau of mass $d$ at height $1$ produces $T_d g$ from a normalized branch $g$. (b)~Splitting a log-concave density at a mode gives $f_{p;a,b}$ with masses $p$ and $q=1-p$; replacing the left branch $a$ by $u$ (shaded) yields a translate of $T_p b$.}\label{fig:plateau}
\end{figure}
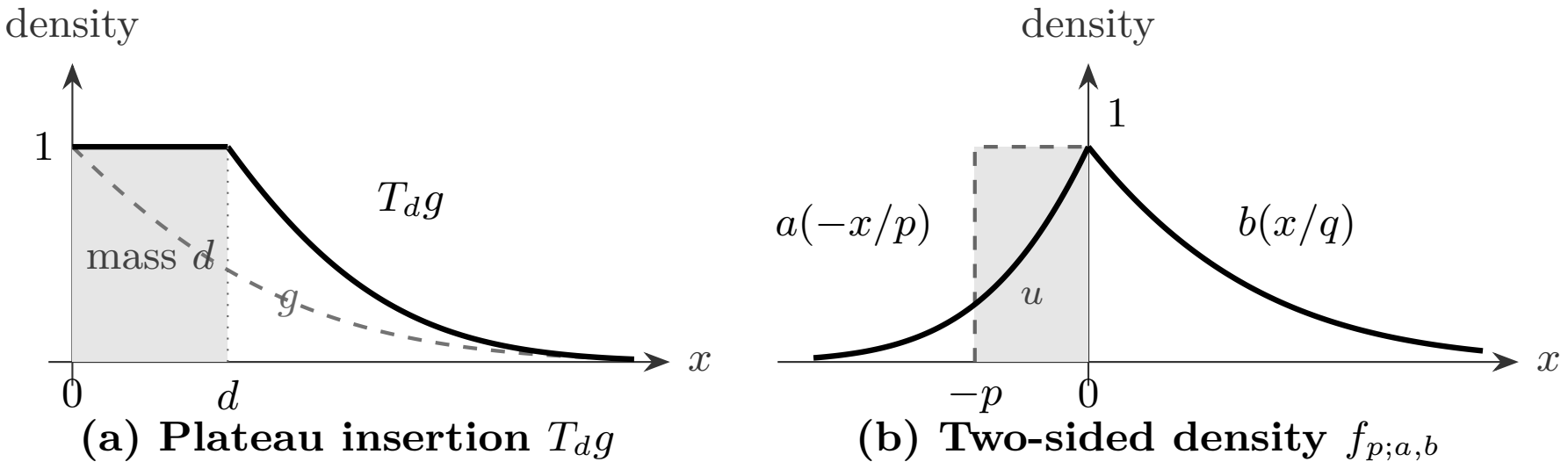

A \emph{normalized branch} is a nonincreasing log-concave probability density on $[0,\infty)$ of height one at zero, extended by zero off its support. We use one-sided endpoint limits. Put $u=\ind_{[0,1]}$ and $e(x)=\e^{-x}\ind_{x\ge0}$. A plateau of mass $d$ is inserted by setting
\[
 T_dg(x)=\begin{cases}
 1&0\le x\le d,\\
 g((x-d)/(1-d))&x>d,\\
 0&x<0.
 \end{cases}
\]
The plateau replaces a whole branch when that branch is uniform. Its contribution to entropy is zero, so $c(T_dg)=(1-d)c(g)$. (See Figure~\ref{fig:plateau}(a).)

 We will prove the following estimate in Subsections~\ref{width}--\ref{positive} independently of the entropy increment bound.
\begin{theorem}[Plateau estimate]\label{plateau}
For a normalized branch $g$ and $0\le d<1$,
\begin{equation}\label{Sbound}
 S(T_dg)\ge \frac{9}{25}\,d(1-d)c(g).
\end{equation}
\end{theorem}

\subsection{Sublevel widths and concavity}\label{width}

Theorem~\ref{plateau} must cover every normalized branch, including densities with flat maxima or bounded support. To achieve this uniformly, we introduce a Jensen upper bound $D_0(g)\ge \KL(g\Vert g*g)$ and rewrite it in terms of sublevel lengths, a coordinate system in which both the entropy and the plateau operator $T_d$ are affine so that arbitrary branches decompose as mixtures of truncated exponentials.

Write a normalized branch as $g=\e^{-V}$ with $V(0)=0$ and set $V=+\infty$ off the support. For $x>0$ in the interior of the support put
\[
 \Psi_V(x)=V(x)-\frac{2}{x}\int_0^x V(y)\dd y,\qquad
 D_0(g)=-\E\log X-\E\Psi_V(X),\qquad X\sim g .
\]
Convexity gives $0\le\Psi_V(x)\le V(x)$. Jensen's inequality for the uniform law on $[0,x]$ gives
\[
 \frac{(g*g)(x)}{g(x)}
  =\int_0^x \exp\{V(x)-V(y)-V(x-y)\}\dd y
  \ge x\exp\{\Psi_V(x)\}.
\]
Taking logarithms and averaging yields
\begin{equation}\label{width-eq:KL}
 \KL(g\Vert g*g)\le D_0(g).
\end{equation}
There is equality whenever $V$ is affine on its effective domain.

\subsubsection{The width of a branch}
Let $L(v)=|\{x:V(x)\le v\}|$ for $v\ge0$, with the right limit at zero. Each such sublevel set is an interval starting at zero, so $L$ determines $g$ up to null sets. We call $L$ the width of $g$. It is nonnegative, nondecreasing and concave. Conversely, the generalized inverse $V(x)=\inf\{v\ge0:L(v)\ge x\}$ on $[0,\infty)$ recovers a convex potential from any such right-continuous $L$. Integrating the sublevel lengths gives
\begin{equation}\label{width-eq:constraints}
 \int_0^\infty \e^{-v} L(v)\dd v=1,\qquad
 c_L:=\int_0^\infty(v-1)\e^{-v}L(v)\dd v=h(g).
\end{equation}
In particular, a plateau of mass $d$ changes $L$ to $d+(1-d)L$ and $c_L$ to $(1-d)c_L$.

Set $A(v)=\int_0^v L(u)\dd u$. We claim that
\begin{equation}\label{width-eq:B}
 \Phi(L):=-D_0(g)
 =\int_0^\infty \e^{-v}
       \big[(2A(v)-L(v))\log L(v)-vL(v)\big]\dd v.
\end{equation}
For any $x>L(0)$ in the support interior with $v=V(x)$, we have $x=L(v)$ and $\int_0^x V(y)\dd y=xv-A(v)$, so pushing Lebesgue measure forward by $V$ yields
\[
 \Phi(L)=L(0)(\log L(0)-1)
       +\int_{(0,\infty)}\e^{-v}
        \left(\log L(v)-v+\frac{2A(v)}{L(v)}\right)\dd L(v).
\]
The first term accounts for the plateau, with $0\log0=0$. For the first and third terms in the integral, use
$\log L\dd L=\dd(L\log L-L)$ and $\dd L/L=\dd\log L$, respectively. Integration by parts cancels the plateau term and gives \eqref{width-eq:B}. There is no boundary term at a finite upper limit of $V$ since $L$ is constant beyond it. The bounds
\begin{equation}\label{width-eq:envelope}
 \min(v,1)\le L(v)\le1+v\qquad(v>0),
\end{equation}
proved below, justify the limits at zero and infinity.

\subsubsection{Representation by truncated exponentials}
For $0<t<\infty$, put $\alpha_t=1-\e^{-t}$ and
\[
 g_t(x)=\e^{-\alpha_t x}\ind_{[0,t/\alpha_t]}(x),\qquad
 L_t(v)=\frac{\min(v,t)}{\alpha_t},\qquad
 c_t=h(g_t)=1-\frac{t}{\e^t-1}.
\]
At the endpoints $g_0=u$ and $g_\infty=e$, the widths are $L_0=1$ and $L_\infty(v)=v$, and the entropies are $0$ and $1$. We use $t$ and $c_t$ interchangeably as parameters since $t\mapsto c_t$ is continuous and strictly increasing on $[0,\infty]$.

Every normalized width admits a unique representation
\begin{equation}\label{width-eq:ray}
 L(v)=\int_{[0,\infty]}L_t(v)\dd\pi(t)
\end{equation}
by a probability measure $\pi$. To see this, let $p=L(0)$, $a=\lim_{v\to\infty}L'_+(v)$ and let $\nu=-L''$ be the distributional curvature measure on $(0,\infty)$. Integrating $L'_+(v)=a+\nu((v,\infty))$ gives
\[
 L(v)=p+av+\int_{(0,\infty)}\min(v,t)\dd\nu(t).
\]
Accordingly, $\pi$ places masses $p$ and $a$ at $0$ and $\infty$, respectively, with density $\alpha_t\dd\nu(t)$ on $(0,\infty)$; the normalization and entropy identities in~\eqref{width-eq:constraints} then give $\pi([0,\infty])=1$ and
\begin{equation}\label{width-eq:entropymean}
 c_L=\int_{[0,\infty]} c_t\dd\pi(t).
\end{equation}
For $v\le t$ we have $v\le L_t(v)\le v/(1-\e^{-v})\le1+v$, and for $v\ge t$ we have $1\le L_t(v)\le1+t$. This proves \eqref{width-eq:envelope}. For each $v>0$, $L_t(v)$ is continuous in $t$ up to both endpoints. Dominated convergence in \eqref{width-eq:B} now gives continuity of $\Phi$ under weak convergence of $\pi$.

\subsubsection{The second variation}

Convexity of $D_0$ in the width will allow us to average estimates for the individual $g_t$. We retain a quantitative remainder in this step because we will also need to control the variation in their entropies.

\begin{theorem}[Concavity for normalized widths]\label{width-thm:concavity}
The functional $\Phi$ is strictly concave on normalized widths. Along a segment $L=(1-\theta)L^{(0)}+\theta L^{(1)}$ put
\[
 \dot L=L^{(1)}-L^{(0)},\qquad
 \dot A(v)=\int_0^v\dot L(u)\dd u,\qquad
 b=\frac{A}{L},\quad P=\frac{\dot A}{A},\quad \eta(v)=\e^{-v}A(v).
\]
For $0<\theta<1$,
\begin{equation}\label{width-eq:strict}
 \frac{\dd^2}{\dd\theta^2}\Phi(L)
 \le-\int_0^\infty b(v)P'(v)^2\eta(v)\dd v .
\end{equation}
\end{theorem}
\begin{proof}
Throughout the proof, dots denote differentiation in $\theta$ and primes denote differentiation in $v$. On any compact subinterval of $(0,1)$, both endpoint widths are bounded by a constant multiple of $L$, which ensures $|\dot L|\le C L$ and $|\dot A|\le C A$ and justifies differentiating~\eqref{width-eq:B} twice under the integral sign via~\eqref{width-eq:envelope}. We obtain
\[
 \frac{\dd^2}{\dd\theta^2}\Phi(L)
 =\int_0^\infty \e^{-v}\left[\frac{4\dot A\dot L}{L}
                            -\frac{2A+L}{L^2}\dot L^2\right]\dd v .
\]
By Fubini's theorem, $\int\eta=\int\e^{-v}L=1$ and
$\int\eta P=\int\e^{-v}\dot L=0$. The identities
$\dot L/L=P+bP'$ and $\eta'/\eta=-1+1/b$ convert the second variation into
\begin{equation}\label{width-eq:varianceform}
 \frac{\dd^2}{\dd\theta^2}\Phi(L)=\E_\eta\!\left[P^2-b(1+2b)(P')^2\right].
\end{equation}
Here the cross term $-2\int\eta PP'$ is integrated by parts, with vanishing boundary terms because $P$ is bounded while $\eta$ tends to zero at both endpoints; moreover, $bP'$ is bounded and $v/2\le b(v)\le v$ by concavity and monotonicity of $L$, so every integral is finite.

To absorb the variance term $\E_\eta[P^2]$, integrate the tangent line to $L$ on $[0,v]$ at each point of differentiability to obtain $A\le vL-v^2L'/2$, which implies
\[
 2A L'\le 2vL L'-v^2(L')^2=L^2-(L-vL')^2\le L^2,\qquad
 b'=1-AL'/L^2\ge\tfrac12 .
\]
The potential $W=-\log\eta$ therefore has $W''=b'/b^2\ge 1/(2b^2)$ almost everywhere. The one-dimensional Brascamp--Lieb variance inequality~\cite{BrascampLieb} gives
\[
 \E_\eta P^2\le\E_\eta[(P')^2/W'']\le 2\E_\eta[b^2(P')^2].
\]

For clarity, on a compact interval $[l,r]\subset(0,\infty)$, let $\bar P$ be the conditional mean of $P$ and set $z(v)=\eta(v)^{-1}\int_l^v(P-\bar P)\eta$. Then $z$ vanishes at the endpoints and $z'-W'z=P-\bar P$. Since $W'$ is locally absolutely continuous, integration by parts gives
\[
 \int_l^r(P-\bar P)^2\eta
 =\int_l^r\big[(z')^2+W''z^2\big]\eta
 =-\int_l^r P'z\eta .
\]
Cauchy--Schwarz with weight $W''$ proves the variance bound on this interval. Boundedness of $P,bP'$ and the estimate $1/W''\le2b^2$ allow $l\downarrow0$ and $r\uparrow\infty$.

Substitution into \eqref{width-eq:varianceform} gives \eqref{width-eq:strict}. If the integral in \eqref{width-eq:strict} vanishes, $P$ is constant, hence zero by its mean. Then $\dot L=0$. The continuity of $\Phi$ proved above extends strict concavity to the closed segment.
\end{proof}

\subsubsection{Curvature in the entropy direction}\label{strength}

\begin{corollary}\label{width-strengthened}
The functional $D_0(g)-c_L^2/20$ is convex in the normalized width $L$ of $g$.
\end{corollary}
\begin{proof}
We estimate $\dot c_L$ in terms of the integral on the right of \eqref{width-eq:strict}. By Fubini's theorem and the mass constraint,
\[
 \int v\eta=2+c_L,\qquad
 \dot c_L=\int(v-2)P\eta=\int(v-2-c_L)P\eta .
\]
The Stein kernel
\[
 \tau(v)=\frac{1}{\eta(v)}\int_v^\infty(y-2-c_L)\eta(y)\dd y
\]
is nonnegative, since the integrand changes sign once from negative to positive and has integral zero. We claim $\tau\le2b$.

To prove the claim let $H=2A-vL\ge0$. Integration by parts gives
\[
 \eta(v)(\tau(v)-v)=\int_0^v \e^{-y}H(y)\dd y
                  -(1-c_L)\int_0^v\eta(y)\dd y.
\]
Since $(A(v)/v^2)'=-H(v)/v^3\le0$, the ratio of $\eta$ to the $\mathrm{Gamma}(3,1)$ density is nonincreasing. Both densities have mass one. Integrating up to $v$ therefore gives
$\int_0^v\eta\ge1-\e^{-v}(1+v+v^2/2)$.

Now use \eqref{width-eq:ray} and \eqref{width-eq:entropymean}. For the width $L_t$ write $\epsilon_t=1-c_t$. Its contribution to $H$ is $H_t(v)=\epsilon_t\e^t(v-t)_+$, with $H_0(v)=v$ and $H_\infty(v)=0$. For $t\ge v$ the contribution to the bound for $\eta(v)(\tau(v)-v)$ is nonpositive. For $t<v$ it is at most
\[
 \e^{-v}\epsilon_t\big[1+v+v^2/2-(1+v-t)\e^t\big]
 \le \e^{-v}\epsilon_t(v-t)^2/2
 \le \e^{-v}vH_t(v)/2.
\]
The first inequality uses $\e^t\ge1+t+t^2/2$. Averaging yields
$\tau-v\le vH/(2A)\le H/L=2b-v$, as claimed.

Finally $vL-A$ is nondecreasing and $\int \e^{-v}(vL-A)\dd v=c_L$. The functions $v$ and $vL-A$ are positively correlated under the unit exponential law. Together with $b\ge v/2$, this gives
\[
 \int b\eta=2+c_L-\int \e^{-v}b(vL-A)\dd v
       \le 2+c_L/2\le5/2 .
\]
Integrating by parts in $\dot c_L$ and applying Cauchy--Schwarz gives
\[
 (\dot c_L)^2=\left(\int\tau P'\eta\right)^2
 \le \left(\int \tau^2\eta/b\right)\int b(P')^2\eta
 \le 4\left(\int b\eta\right)\int b(P')^2\eta\le 10\frac{\dd^2}{\dd\theta^2}D_0(g).
\]
The bounds on $P,bP'$ and $\tau$ justify the integration by parts. Since $c_L$ is affine in $\theta$, this proves the corollary.
\end{proof}

\subsection{Convexity along truncated exponentials and a quadratic chord bound}\label{sec:canonical}

We now compare the truncated exponentials with the same plateau attached to each. The key point is that their entropy before insertion gives the right parameter for convexity. An affine bound in this parameter will pass directly to arbitrary branches by \eqref{width-eq:entropymean}.

\begin{theorem}[Convexity in the entropy parameter]\label{canon-thm:canonical}
For each $0\le d<1$, the function $c_t\mapsto D_0(T_dg_t)$ is strictly convex on $[0,1]$. In particular,
\begin{equation}\label{canon-eq:chord}
 D_0(T_dg_t)\le1-c_t[1-D_0(T_de)],
\end{equation}
with strict inequality for $0<t<\infty$.
\end{theorem}

\subsubsection{The derivative with respect to entropy}

We express the derivative as an average over $(0,t)$. Both the integrand and the averaging measure depend on $t$. Coupling the measures through their quantiles will let us compare these averages pointwise.

Fix $0\le d<1$, put $q=1-d$, and, for $0<t<\infty$, write
\[
 \alpha=\alpha_t=1-\e^{-t},\qquad \lambda=\frac\alpha q,\qquad
 B=d+\frac t\lambda,\qquad r=\lambda d.
\]
The density $T_dg_t$ equals one on $[0,d]$ and $\exp[-\lambda(x-d)]$ on $[d,B]$. On the latter interval $\Psi_V(x)=\lambda d(x-d)/x$, so that
\begin{equation}\label{canon-eq:D0physical}
 D_0(T_dg_t)
 =-\int_0^d\log x\dd x
  -\int_d^B \e^{-\lambda(x-d)}
       \left[\log x+\lambda d\frac{x-d}{x}\right]\dd x .
\end{equation}

As the slope $\lambda$ varies, the right endpoint $B$ adjusts to keep the mass of the tail equal to $q$. Differentiating its normalization gives
\[
 \e^{-t}\frac{\dd B}{\dd\lambda}
 =\int_d^B(x-d)\e^{-\lambda(x-d)}\dd x.
\]
With this endpoint term included, differentiation of \eqref{canon-eq:D0physical} yields
\begin{equation}\label{canon-eq:dlambda}
 \frac{\dd D_0}{\dd\lambda}
 =\int_d^B (x-d)\e^{-\lambda(x-d)}
 \left[\log\frac{x}{B}+\frac{\lambda d^2}{B}
                     -\frac{d(1+\lambda d)}{x}\right]\dd x.
\end{equation}
This calculation also applies at $d=0$, since $\log x$ is integrable at zero and differentiation of the exponential factor introduces an extra factor $x$. Now
\[
 \frac{\dd c_t}{\dd t}=\frac{\e^{-t}(t-\alpha)}{\alpha^2},\qquad
 \frac{\dd c_t}{\dd\lambda}=\frac{q(t-\alpha)}{\alpha^2}.
\]
Substituting $v=\lambda(x-d)$ in \eqref{canon-eq:dlambda} gives
\begin{equation}\label{canon-eq:rawderivative}
 \frac{\dd D_0(T_dg_t)}{\dd c_t}
 =\frac q{t-\alpha}\int_0^t v \e^{-v}
 \left[
 \log\frac{r+v}{r+t}+\frac{r^2}{r+t}
                 -\frac{r(1+r)}{r+v}
 \right]\dd v .
\end{equation}

To remove $t$ from the bracket, except through $r$, write its negative as
\[
 \int_v^t\left[\frac1{r+u}+\frac{r(1+r)}{(r+u)^2}\right]\dd u
 +\frac r{r+t}.
\]
Set $M(u)=\int_0^u v\e^{-v}\dd v=1-(1+u)\e^{-u}$, and put
\[
 C(u)=\frac{M(u)}{1-\e^{-u}}=1-\frac{u}{\e^u-1},\qquad k(u)=\frac{C(u)}u.
\]
Interchanging the integrals and integrating the term $M(t)r/(r+t)$ by parts, we find that the negative of the integral in \eqref{canon-eq:rawderivative} is
\[
 \int_0^t\left\{
 M(u)\left[\frac1{r+u}+\frac{r^2}{(r+u)^2}\right]
 +\frac{ru\e^{-u}}{r+u}\right\}\dd u
 =\int_0^t(1-\e^{-u})K(u,r)\dd u,
\]
where
\[
 K(u,r)=\frac{r}{r+u}+C(u)\frac{r+u-ru}{(r+u)^2}
 \qquad(u>0,\ r\ge0).
\]
For $r=0$ the endpoint term vanishes and $M(u)/u=O(u)$ near zero. Let $a(t)=\int_0^t(1-\e^{-u})\dd u=t-\alpha_t$, and let $U_t$ have density $(1-\e^{-u})\ind_{\{0<u<t\}}/a(t)$. We have obtained the identity
\begin{equation}\label{canon-eq:derivative}
 \frac{\dd D_0(T_dg_t)}{\dd c_t}
 =-q\,\E K\!\left(U_t,\frac d q\alpha_t\right).
\end{equation}

\subsubsection{Monotonicity along coupled quantiles}

Two directions suffice to compare the integrands in \eqref{canon-eq:derivative}. In one direction $r$ stays fixed, while in the other it varies proportionally to $u$.

\begin{lemma}\label{canon-lem:monotonicity}
The function $K(u,r)$ strictly decreases along every differentiable path satisfying
\[
 u'>0,\qquad 0\le r'\le(r/u)u'.
\]
\end{lemma}
\begin{proof}
We first record the elementary bounds $0<C(u)<1$, $0<C'(u)<1/2$, and $k'(u)<0$, which follow directly from
\[
 C'(u)=\frac{\e^u(u-1)+1}{(\e^u-1)^2},\qquad
 k'(u)=-\frac1{u^2}+\frac1{4\sinh^2(u/2)}.
\]
The numerator in $C'$ increases from zero, and the upper bound on $C'$ is equivalent to $\sinh u>u$.

At fixed $r$, differentiation gives
\[
 \begin{aligned}
 -(r+u)^3\partial_u K
 &=u(C-uC')
 +r\{u+C(1-u)-u(2-u)C'\}\\
 &\quad+r^2\{1+C-(1-u)C'\}.
 \end{aligned}
\]
The constant coefficient is positive by $k'<0$, and the quadratic coefficient exceeds $1/2$. For $0<u\le1$ the linear coefficient is at least $u-u(2-u)/2=u^2/2$. For $u\ge1$ it is at least $1-[u(2-u)]_+/2\ge1/2$.

At fixed $z=r/u$, we have
\[
 K(u,zu)=\frac{z}{1+z}+\frac{k(u)}{1+z}
                         -\frac{zC(u)}{(1+z)^2},
\]
which strictly decreases since $k'<0<C'$. Every allowed tangent vector is a nonzero nonnegative combination of $(1,0)$ and $(1,r/u)$. This proves the claim, including $r=0$.
\end{proof}

\begin{lemma}\label{canon-lem:coupling}
For every $s\ge0$, the map $t\mapsto\E K(U_t,s\alpha_t)$ is strictly decreasing on $(0,\infty)$.
\end{lemma}
\begin{proof}
For $z\in(0,1)$, let $u=u_t(z)$ be the $z$-quantile of $U_t$, so that $a(u)=z a(t)$. Differentiating at fixed $z$ gives
\[
 \frac{\partial_t u_t(z)}{u_t(z)}
 =\frac{a(u)}{u(1-\e^{-u})}\frac{\alpha_t}{a(t)}
 \ge\frac{\alpha_t}{2a(t)}
 >\frac{\e^{-t}}{\alpha_t}.
\]
The first inequality follows by concavity of $1-\e^{-u}$ and the second from
$\alpha_t^2-2\e^{-t}a(t)=2\e^{-t}(\sinh t-t)>0$.
Consequently, the path $(u_t(z),s\alpha_t)$ satisfies the hypotheses of Lemma~\ref{canon-lem:monotonicity}. Since the expression for $K(u,zu)$ in the preceding proof shows that $0\le K(u,r)\le 1$, integrating this pointwise decrease over $z\in(0,1)$ completes the proof.
\end{proof}

\begin{proof}[Proof of Theorem~\ref{canon-thm:canonical}]
By \eqref{canon-eq:derivative} and Lemma~\ref{canon-lem:coupling}, the derivative with respect to $c_t$ is strictly increasing. The widths $d+qL_t$ converge at both endpoints, and \eqref{width-eq:envelope} gives continuity in \eqref{width-eq:B}. Strict convexity therefore holds on the closed interval. The chord between $D_0(T_du)=D_0(u)=1$ and $D_0(T_de)$ gives \eqref{canon-eq:chord}.
\end{proof}

\subsubsection{From truncated exponentials to arbitrary branches}

\begin{theorem}[An affine bound for a normalized branch]\label{canon-thm:general}
For every normalized branch $g$ and $0\le d<1$,
\[
 \KL(T_dg\Vert T_dg*T_dg)
 \le D_0(T_dg)
 \le1-h(g)[1-D_0(T_de)].
\]
The second bound is attained by $g=u$ and $g=e$.
\end{theorem}
\begin{proof}
The first inequality is \eqref{width-eq:KL}. Represent the width of $g$ by \eqref{width-eq:ray}. Inserting the plateau preserves the mixture, since
$d+qL=\int(d+qL_t)\dd\pi(t)$. Apply Theorem~\ref{width-thm:concavity} to this mixture and Theorem~\ref{canon-thm:canonical} to each of its terms. Then
\[
 D_0(T_dg)
 \le\int D_0(T_dg_t)\dd\pi(t)
 \le\int\{1-c_t[1-D_0(T_de)]\}\dd\pi(t).
\]
Continuity under weak convergence justifies the first inequality for arbitrary mixtures. The identity \eqref{width-eq:entropymean} evaluates the last integral, and the endpoint laws give equality.
\end{proof}

\subsubsection{A quadratic improvement without a plateau}
At $d=0$, Theorem~\ref{canon-thm:general} gives $S(g)\ge0$. To sharpen the estimate for the hazard, we retain both the gap below the chord on each truncated exponential and the variance arising from mixing the widths.

\begin{lemma}[Quantitative chord bound]\label{chord0}
Every normalized branch $g$ satisfies
\[
 S(g)\ge\frac1{20}c(g)(1-c(g)).
\]
\end{lemma}
\begin{proof}
Put $H(c_t)=1-(1-\gamma)c_t-D_0(g_t)$. By Theorem~\ref{canon-thm:canonical}, $H$ is concave with zero endpoint values. Two interior evaluations suffice. Writing $B=t/(1-\e^{-t})$ and integrating $-\log x$ against $g_t$ by the exponential series gives
\[
 H(c_t)=1+\log B-B\sum_{j\ge0}\frac{(-t)^j}{j!(j+1)^2}-(1-\gamma)c_t.
\]
Evaluating at $t=1$ and $T=\log 4$ by truncating the alternating series at $j=8$ and applying the enclosures in Appendix~\ref{constants} (with $\e^{-t}=(\e^{-t/2})^2$) gives $0.418<c_1<0.419$ with $H(c_1)>0.0215$, and $0.537<c_T<0.538$ with $H(c_T)>0.0232$. By concavity, the secant from $0$ to $c_1$ yields $H(c)\ge c/20$ on $[0,c_1]$, the secant from $c_T$ to $1$ yields $H(c)\ge(1-c)/20$ on $[c_T,1]$, and on $[c_1,c_T]$ we have $H(c)\ge 0.0215>1/80$, establishing $H(c)\ge c(1-c)/20$ on all of $[0,1]$.

For a general width mixture \eqref{width-eq:ray}, the curvature estimate of Corollary~\ref{width-strengthened} and \eqref{width-eq:KL} yield
\[
 S(g)\ge \int H(c_t)\dd\pi(t)+\frac1{20}\Var_\pi(c_t)
 \ge \frac{c(g)(1-c(g))}{20}.
\]
The variance exactly cancels the loss in averaging the quadratic lower bound.
\end{proof}

\subsection{The exponential plateau and the plateau identity}\label{positive}

By Theorem~\ref{canon-thm:general} and $c(T_dg)=(1-d)c(g)$,
\[
 S(T_dg)\ge c(g) S_0(d),\qquad
 S_0(d)=1-(1-\gamma)(1-d)-D_0(T_de).
\]
This reduces Theorem~\ref{plateau} entirely to the single branch $T_de$ with an exponential tail. Because $S_0(d)$ vanishes at both endpoints $d=0$ and $d=1$, factoring out $d(1-d)$ produces an explicit integral with a strictly positive kernel.

\begin{proposition}\label{integral}
For $0<d<1$, let $F(d)=S_0(d)/(d(1-d))$. Then
\begin{equation}\label{kernel}
 F(d)=\int_0^\infty
 \frac{(t-1)\big[(1+t)\e^{-t}-\ind_{\{t<1\}}\big]}{t[d+(1-d)t]}\dd t .
\end{equation}
The function $F$ is strictly convex, has its minimum in $(0,1/4)$, and satisfies $F(d)>9/25$.
\end{proposition}

\begin{proof}
Put $r=d/(1-d)$ and $\mathcal L(r)=\int_0^\infty \e^{-t}/(r+t)\dd t$.
For $X\sim T_de$, integration over the plateau and the tail gives
\[
 \E\log X=\log d-d+(1-d)\mathcal L(r),\qquad
 \E\Psi_V(X)=d[1-r\mathcal L(r)].
\]
It follows that $D_0(T_de)=\log(1+1/r)+(r-1)\mathcal L(r)$.
Writing the logarithm as $\int_0^1(r+t)^{-1}\dd t$ yields
\[
 S_0(d)=\int_0^\infty\frac{w(t)}{r+t}\dd t-\frac{1-\gamma}{1+r},
 \qquad w(t)=(1+t)\e^{-t}-\ind_{\{t<1\}} .
\]
Since $w(t)\sim -t^2/2$ near zero, dominated convergence as $d\downarrow 0$ combined with $D_0(e)=\gamma$ yields $\int_0^\infty w(t)/t\dd t=1-\gamma$, and subtracting this identity inside the integral gives~\eqref{kernel}. For every $t>0$ with $t\ne 1$, the numerator $(t-1)w(t)$ is strictly positive while $[d+(1-d)t]^{-1}$ is strictly convex in $d$, so $F$ is strictly convex. Moreover, $F'(0+)=-\infty$, because the differentiated integrand at $d=0$ behaves like $-1/(2t)$ as $t\downarrow 0$; monotone convergence applies to its negative part on $(0,1)$, while the integral over $(1,\infty)$ remains bounded near $d=0$.

A single tangent now gives a uniform lower bound. With $L=\mathcal L(1/3)$ and $\mathcal L'=\mathcal L-1/r$, we obtain
\begin{align*}
 F(1/4)&=4\gamma+\tfrac{32}{9}L-\tfrac{32}{3}\log 2+\tfrac43,\\
 F'(1/4)&=-16\gamma-\tfrac{1024}{81}L+\tfrac{256}{9}\log 2+\tfrac{112}{27}.
\end{align*}
The enclosures in Appendix~\ref{constants} give $F(1/4)>0.36170$ and $0.0045<F'(1/4)<0.0046$. Consequently
\[
 F(d)\ge F(1/4)+(d-1/4)F'(1/4)>0.36170-0.0046/4>0.36.
\]
The derivative signs and strict convexity give the location and uniqueness of the minimizer.
\end{proof}

This proves Theorem~\ref{plateau}, including $d=0$ by continuity. The minimum of $F$ is the best coefficient for the auxiliary estimate on $S_0$. The passage from $D$ to $D_0$ may lose sharpness in the estimate for $S$.

\begin{remark}
We will also need the behavior at the exponential endpoint. Differentiating the formula for $D_0$ gives
\begin{equation}\label{exder}
 \frac{\dd}{\dd r}D_0(T_{r/(1+r)}e)
 =r\big[\mathcal L(r)-(1+r)^{-1}\big]\ge0,
\end{equation}
where the sign follows from Jensen's inequality. Since $\mathcal L(r)=O(1+|\log r|)$ at zero, we have
$S_0(d)=(1-\gamma)d+O(d^2|\log d|)$.
\end{remark}

Combining Proposition~\ref{res} with Theorem~\ref{plateau} yields the following identity for a branch with a plateau.

\begin{corollary}[Plateau identity]\label{flow}
Let $g$ be a normalized branch, $0<p<1$ and $q=1-p$. Then
\begin{align}
 \delta(T_p g)&=q^2\delta(g)+p^2\frac{\kappa}{2}
 +\kappa pq(1-c(g))+2q^2\int_0^p\frac{S(T_t g)}{(1-t)^3}\dd t.\label{flowid}
\end{align}
In particular the last term is at least $\tfrac{18}{25}(pq+q^2\log q)c(g)$.
\end{corollary}
\begin{proof}
We apply~\eqref{tail} directly to $T_p g$. Rescaling the region $x>p$ contributes $q^2\delta(g)$, whereas for $0<x<p$ the survival probability is $1-x$ and the residual law rescaled to height one is $T_t g$ with $t=(p-x)/(1-x)$, giving $(1-x)|\dd x|=q^2\dd t/(1-t)^3$. Integrating the $(1-c_x)$ term produces $\kappa[p^2/2+pq(1-c(g))]$, and substituting~\eqref{Sbound} together with $\int_0^p t(1-t)^{-2}\dd t=p/q+\log q$ yields the lower bound.
\end{proof}

\section{Linear stability for the sum}\label{sum-stability}
\subsection{Hazard variation and linear stability on a half-line}\label{haz}
An exponential law is characterized by a constant hazard rate. To measure how far a decreasing branch departs from this baseline, we reparametrize the half-line by the cumulative hazard $H=-\log Q$, a coordinate in which $H(X)$ always follows a unit exponential law. For a normalized branch $g$, let $Q$ and $\lambda$ now denote its survival function and hazard rate. Set $H=-\log Q$, $x(t)=H^{-1}(t)$ for $t\ge0$, and
\[
 \ell(t)=\log\lambda(x(t)),\qquad
 I(g)=\int_0^\infty \e^{-s}(1-\e^{-s})\dd\ell(s).
\]
The ratio $Q(x)/g(x)=\int_0^\infty g(x+v)/g(x)\dd v$ is nonincreasing by log-concavity. Consequently $\ell$ is nondecreasing. Since $\ell(t)-t=\log g(x(t))$ is nonincreasing, $\ell$ is 1-Lipschitz. We have $\ell(0)=0$, $x'(t)=\e^{-\ell(t)}$ and $H(X)\sim\Exp(1)$ when $X\sim g$.

\begin{lemma}[A dispersion bound]\label{disp}
For independent $X,Y$ of law $g$,
\begin{equation}\label{dispersion}
 I(g)=\tfrac12\E|\log\lambda(X)-\log\lambda(Y)|,\qquad
 \delta(g)\ge\kappa I(g)\ge \frac{\kappa}{2}(1-c(g))^2 .
\end{equation}
Moreover
\begin{equation}\label{Ip}
 I(T_p g)=q^2 I(g)+p^2/2+pq(1-c(g)).
\end{equation}
\end{lemma}
\begin{proof}
The first equality follows by integrating over the event that $s$ separates two independent exponential observations. Given $X\ge x(t)$, the variable $H(X)-t$ is again unit exponential. Therefore
\[
 1-c_{x(t)}=\E[\ell(t+E)-\ell(t)]
 =\int_t^\infty \e^{-(s-t)}\dd\ell(s),\qquad E\sim\Exp(1).
\]
In particular $0\le c(g)\le1$. Tonelli's theorem yields
\[
 \int g(x)Q(x)(1-c_x)\dd x
 =\int_0^\infty \e^{-2t}\int_t^\infty\e^{-(s-t)}\dd\ell(s)\dd t=I(g).
\]
Because every residual law of $g$ is again decreasing and log-concave, combining~\eqref{tail} with Theorem~\ref{plateau} at $d=0$ yields the first inequality in~\eqref{dispersion}. Under the change of variable $z=1-\e^{-s}$, the measure $\e^{-s}\dd\ell(s)$ has density at most one and total mass $1-c(g)$, so its first moment is bounded below by $\int_0^{1-c(g)} z\dd z$, giving the second inequality. Finally, splitting the integral for $I(T_p g)$ at $p$ just as in Corollary~\ref{flow} yields~\eqref{Ip}.
\end{proof}

The dispersion in~\eqref{dispersion} measures differences of log hazards. Selecting a single hazard value $\beta=\exp(\ell(m))$ as the rate of the approximating exponential splits the error into a left region $[0,m]$ and a tail region $[m,\infty)$; the choice $m=27/80$ balances the left-hand coefficient $\e^m(1-m/4+m^2/36)$ against the tail coefficient $\e^{-1}/(1-\e^{-m})$, keeping both below $1.288$.

\begin{lemma}[Comparison with an explicit exponential]\label{hazcomp}
Put $m=27/80$ and $\beta=\exp(\ell(m))$. For $k_\beta(x)=\beta\e^{-\beta x}\ind_{x\ge0}$ one has
\[
 \TV(g,k_\beta)\le 1.288 I(g).
\]
\end{lemma}
\begin{proof}
By log-concavity, the set $\{x\ge 0 : g(x)\ge k_\beta(x)\}$ is a single interval, so the total variation distance equals the oscillation of the survival-function difference. Evaluated at $x(t)$, this difference is
\[
 D(t)=\e^{-t}-\exp\left(-\int_0^t r(s)\dd s\right),\qquad r(s)=\e^{\ell(m)-\ell(s)}.
\]
For a finite support, beyond its endpoint the difference increases to zero and cannot enlarge the oscillation. Set $w(s)=\e^{-s}(1-\e^{-s})$ and $h=\ell(m)$. Since $r\le1$ after $m$, one has
\begin{align*}
 D(t)&\le \e^{-t}\int_0^{\min(t,m)}(r(s)-1)\dd s
 =\e^{-t}\int_0^m\min(t,s)r(s)\dd\ell(s)\\
 &\le\int_0^m w(s)\e^{h-\ell(s)}\frac{s}{1-\e^{-s}}\dd\ell(s).
\end{align*}
where we used $\min(t,s)\e^{-t}\le s\e^{-s}$ for $s\le m<1$. Define $\phi(v)=v/(\e^v-1)$ with $\phi(0)=1$. Since the $1$-Lipschitz property of $\ell$ gives $s\le m-h+\ell(s)$ and $v/(1-\e^{-v})$ is increasing,
\[
 \e^{h-\ell(s)}\frac{s}{1-\e^{-s}}
 \le \e^m \phi(m-h+\ell(s)).
\]
On $[0,m]$ the weight $w$ increases, while $\phi(m-h+\ell(s))$ is nonincreasing. By the reversed Chebyshev integral inequality under $\dd\ell/h$, the bound on $D(t)$ is at most $\int_0^m w\dd\ell$ times
\[
 \frac{\e^m}{h}\int_{m-h}^m \phi(v)\dd v
 \le \frac{\e^m}m\int_0^m \phi(v)\dd v
 \le \e^m\left(1-\frac m4+\frac{m^2}{36}\right)<1.288 .
\]
Here $\phi(v)\le1-v/2+v^2/12$ follows by multiplying out the exponential series, and $\e^m<1.40145$. When $h=0$ the positive part is zero.

For the other side we use a one-sided integral inequality. Let $l\ge0$ be continuous nondecreasing, $l(0)=0$, $R=\int_0^t\e^{-l(s)}\dd s$ and $k(v)=\inf\{s:l(s)>v\}$, with $\inf\varnothing=\infty$. Then
\[
 \e^{-R}-\e^{-t}\le\e^{-1}\int_0^\infty\e^{-s}\dd l(s).
\]
To verify this, write $R=\int_0^\infty\e^{-v}\min(t,k(v))\dd v$ by layer integration and note that $\int\e^{-s}\dd l(s)=\int\e^{-k(v)}\dd v$. The elementary inequality
\[
 \min(t,k)+\exp(R-1+v-k)\ge \min(t,R+v)
\]
follows by minimizing $k+\exp(R-1+v-k)$ when $k<t$. Integrating against $\e^{-v}$ gives $R+\e^{R-1}\int\e^{-s}\dd l(s)\ge R+1-\e^{R-t}$, as required.

For $t\le m$ one has $D(t)\ge0$. For $t\ge m$, use $\int_0^m r(s)\dd s\ge m$ and apply the preceding inequality with $l(s)=\ell(m+s)-\ell(m)$ to obtain
\[
 \sup(-D)\le \e^{-1}\int_m^\infty\e^{-s}\dd\ell(s)
 \le\frac{\e^{-1}}{1-\e^{-m}}\int_m^\infty\e^{-s}(1-\e^{-s})\dd\ell(s).
\]
The last coefficient is less than $1.288$ since $\e^m>1.4014$ and $\e>2.718$. Adding the two bounds controls the oscillation of $D$ and proves the claim.
\end{proof}

For large dispersion a comparison with the uniform distribution improves this estimate. After a suitable choice of scale, the quantile of the branch lies between the uniform and exponential quantiles at every probability level.

\begin{lemma}[Sharp uniform bound for decreasing branches]\label{universalTV}
Let $\beta_*>1$ be the unique solution of $\log\beta=\beta^2\e^{-\beta}$ and put
\[
 d_* = 1-\frac{1+\log\beta_*}{\beta_*}+\e^{-\beta_*}.
\]
Then every normalized branch $g$ admits a rate $\alpha>0$ with
\[
 \TV(g,k_\alpha)\le d_*=\inf_{k\in\calE}\TV(u,k)<0.28232 .
\]
Consequently any universal coefficient $C$ in $\inf_{k\in\calE}\TV(f,k)\le C\delta(f)$ satisfies $C\ge d_*/(\gamma-1/2)$.
\end{lemma}
\begin{proof}
For the uniform density, aligning the left endpoints maximizes the overlap with any decreasing exponential of fixed rate, because it simultaneously maximizes the intersection of every pair of superlevel intervals at common height; reflection yields the same optimum for increasing exponentials. Direct integration then gives
\[
 \TV(u,k_\beta)=
 \begin{cases}
 \e^{-\beta}&0<\beta\le1,\\
 1-(1+\log\beta)/\beta+\e^{-\beta}&\beta>1 .
 \end{cases}
\]
On $(1,\infty)$, the derivative in $\beta$ shares the sign of $\log\beta-\beta^2\e^{-\beta}$, which increases strictly from $-1/\e$ to $+\infty$ (its derivative is at least $1/2-\e^{-1}$ on $[1,2]$, and both terms increase for $\beta\ge 2$). Consequently $\beta_*$ is the unique minimizer, and evaluating at $\beta=1.695$ via the series in Appendix~\ref{constants} (with $\e^{-\beta}=(\e^{-\beta/2})^2$) gives the stated upper bound.

For general $g$, the quantile $x(t)$ in hazard coordinates is concave since $x'=\e^{-\ell}$ is nonincreasing. Write $u_0(t)=1-\e^{-t}$ for the corresponding uniform quantile. Since $x'(t)/u_0'(t)=\e^{t-\ell(t)}$ is nondecreasing, $x(t)/u_0(t)$ is nondecreasing, while $x(t)/t$ is nonincreasing. Let $t_0$ be the unique positive solution of $t_0=\beta_* u_0(t_0)$ and set $\alpha=t_0/x(t_0)$. The two monotonicities give
\[
 \begin{cases}
 t\le\alpha x(t)\le\beta_*u_0(t)&0\le t\le t_0,\\
 \beta_*u_0(t)\le\alpha x(t)\le t&t\ge t_0 .
 \end{cases}
\]
It follows that $\e^{-t}-\e^{-\alpha x(t)}$ lies between $0$ and $\e^{-t}-\e^{-\beta_*u_0(t)}$ for every $t\ge 0$, so the oscillation characterization from Lemma~\ref{hazcomp} yields $\TV(g,k_\alpha)\le d_*$. Computing $\delta(u)=\gamma-1/2$ from the triangular self-convolution of $u$ gives the lower bound on $C$.
\end{proof}

\begin{lemma}[Distances to the endpoint densities]\label{easy}
For every normalized branch,
\[
 \TV(g,e)\le\e^{-1},\qquad \TV(g,u)\le\min\{c(g),\e^{-1}\}.
\]
\end{lemma}
\begin{proof}
Since $\lambda\ge 1$ and $g\le 1$, we have $(1-x)_+\le Q(x)\le \e^{-x}$ for all $x\ge 0$. Because $\log(g/e)$ is concave and vanishes at the origin, the total variation distance to $e$ is at most $\sup_{x\ge 0}[\e^{-x}-(1-x)_+]=\e^{-1}$.

For the uniform density $u$, monotonicity and $g\le 1$ give $\TV(g,u)=Q(1)\le \e^{-1}$. To prove $Q(1)\le c(g)=h(g)$, set $b=g(1)\in[0,1]$. The endpoint cases $b=0$ and $b=1$ follow immediately from monotonicity and normalization. When $b\in(0,1)$, concavity of $z\mapsto -z\log z$ on $[b,1]$ yields the chord bound
\[
 -z\log z\ge \frac{-b\log b}{1-b}(1-z),\qquad z\in[b,1].
\]
Since $g(x)\in[b,1]$ on $[0,1]$ and $\int_0^1 (1-g(x))\dd x=Q(1)$, integrating this bound over $[0,1]$ and using $g(x)\le b$ on $[1,\infty)$ gives
\[
 h(g)=\int_0^1 (-g\log g)+\int_1^\infty (-g\log g)
 \ge Q(1)\left(\frac{-b\log b}{1-b}-\log b\right)
 = Q(1)\frac{-\log b}{1-b}\ge Q(1),
\]
where the final inequality follows from $-\log b\ge 1-b$ on $(0,1)$.
\end{proof}

Incorporating the quadratic chord refinement of Lemma~\ref{chord0} sharpens the dispersion estimate of Lemma~\ref{disp} and yields the target half-line constant.

\begin{proposition}[Improved hazard bound]\label{improved}
Every normalized branch $g$ satisfies
\begin{equation}\label{hsur}
 \delta(g)\ge \kappa I(g)+\frac1{10}I(g)\big(\tfrac12-I(g)\big).
\end{equation}
In particular, with $L_*=28/25$ there is an exponential density $k$ with
$\TV(g,k)\le L_*\delta(g)/\kappa$.
\end{proposition}
\begin{proof}
Put $u=\e^{-t}$, $j(u)=\ell'(-\log u)$ and $b(u)=\int_0^u j(v)\dd v$. We have $0\le j\le1$ almost everywhere. The residual entropy calculation in Lemma~\ref{disp} gives $1-c_{x(t)}=b(u)/u$, and
\[
 I(g)=\int_0^1(1-v)j(v)\dd v=\int_0^1 b(u)\dd u.
\]
By Tonelli's theorem,
\begin{align*}
 \int_0^\infty \e^{-2t}c_{x(t)}(1-c_{x(t)})\dd t
 &=\int_0^1\frac{b(u)(u-b(u))}{u}\dd u\\
 &=\int_0^1\!\int_0^1 j(v)(1-j(w))[-\log\max(v,w)]\dd v\dd w\\
 &\ge I(g)\big(\tfrac12-I(g)\big).
\end{align*}
The last step uses $-\log\max(v,w)\ge 1-\max(v,w)\ge(1-v)(1-w)$. Applying Lemma~\ref{chord0} to the rescaled residual branches in \eqref{tail} now gives \eqref{hsur}.

To deduce the linear total variation bound, we split at the threshold $I(g)=0.253$, chosen so that the uniform distance bound of Lemma~\ref{universalTV} takes over precisely where the quadratic surplus in~\eqref{hsur} becomes small. If $I(g)\ge 0.253$, Lemma~\ref{universalTV} furnishes an exponential $k$ with $\TV(g,k)\le 0.28232<L_*I(g)\le L_*\delta(g)/\kappa$. Otherwise, $I(g)<0.253$ and $\kappa<0.155$ yield
\[
 \frac{L_*}{\kappa}\delta(g)
 \ge L_*\left(1+\frac{0.247}{10\kappa}\right)I(g)
 \ge 1.288 I(g).
\]
Lemma~\ref{hazcomp} gives the desired exponential in this case.
\end{proof}

\subsection{A mixed transport inequality at a mode}\label{rectangle}

We next compare the two sides of a mode. For normalized branches $a,b$, fix $0<p<1$, put $q=1-p$, and set
\[
 f_{p;a,b}(x)=a(-x/p)\ind_{\{x<0\}}+b(x/q)\ind_{\{x\ge0\}},
 \qquad \J_{a,b}=\J(f_{p;a,b}).
\]
Replacing either branch by $u$ produces, up to translation and reflection, a branch with a plateau (Figure~\ref{fig:plateau}(b)). The next inequality bounds the entropy increase by the two quantities obtained in this way.

\begin{theorem}[Modal rectangle inequality]\label{rect-thm:rectangle}
For every pair of normalized branches,
\[
 \J_{a,b}+\J_{u,u}\le\J_{a,u}+\J_{u,b}.
\]
Here $\J_{u,u}=1/2$, since the self-convolution of a uniform density on an interval of length one is triangular.
\end{theorem}

To prove Theorem~\ref{rect-thm:rectangle}, we interpolate the left and right branches independently from the uniform density via monotone quantile transport. While the input entropy splits additively in the two interpolation parameters and drops out of the rectangle difference, the mixed second derivative of the output entropy is governed by a conditional covariance, since when $X+Y$ is held fixed, widening the separation between $X$ and $Y$ pushes the left and right transport velocities in opposite directions.

\subsubsection{Entropy under two simultaneous displacements}

\begin{proposition}\label{affine-mix}
Let $S_{s,t}=S_0+sV+tW$ on a compact parameter rectangle $[s_0,s_1]\times[t_0,t_1]$, where $S_0,V,W$ are bounded random variables. At each parameter assume that $S=S_{s,t}$ has a log-concave density, that the conditional means
\[
 v(z)=\E[V\mid S=z],\qquad w(z)=\E[W\mid S=z]
\]
admit nondecreasing versions on the support with a common Lipschitz bound independent of $(s,t)$, and that $\Cov(V,W\mid S)\le0$ almost surely. Then $H(s,t)=h(S_{s,t})$ satisfies
\[
 H(s_1,t_1)+H(s_0,t_0)\le H(s_1,t_0)+H(s_0,t_1).
\]
\end{proposition}

\begin{proof}
To allow moving support endpoints, we regularize only the output. For an independent standard normal $N$, put $Z=S+\sigma N$, $\sigma>0$, and denote its density by $Q=\e^{-U}$. Write $A(z)=\E[V\mid Z=z]$ and $B(z)=\E[W\mid Z=z]$. Differentiating the Gaussian kernel gives
\[
 Q_s=-(QA)',\qquad Q_t=-(QB)',\qquad Q_{st}=(Q\,\E[VW\mid Z=\cdot])'',
\]
where primes denote spatial derivatives. Substituting these identities into $H_\sigma(s,t)=h(Z)$ and integrating by parts via $\int (QA)'(QB)'/Q=\int Q(A'B'+U''AB)$ yields
\begin{align*}
 \partial_{st} H_\sigma
 &=\int U Q_{st}-\int Q_sQ_t/Q\\
 &=-\E[A'(Z)B'(Z)]+\E[U''(Z)\Cov(V,W\mid Z)] .
\end{align*}
For fixed $\sigma>0$, the boundedness of $S_0,V,W$ ensures that $Q$ has Gaussian tails, $|\log Q|$ grows at most quadratically, and the ratios of the relevant derivatives of $Q$ to $Q$ grow at most polynomially, which justifies differentiating under the integral sign and dropping boundary terms.

The Gaussian score identities yield
\[
 A'(z)=\sigma^{-2}\Cov(v(S),S\mid Z=z)\ge0,\qquad
 U''(z)=\sigma^{-2}-\sigma^{-4}\Var(S\mid Z=z)\ge0 .
\]
The first sign uses monotonicity of $v$, and the second follows from log-concavity of the Gaussian convolution. Likewise $B'\ge0$.
Conditioning first on $S$ and then on $Z$ gives
\begin{align*}
 \Cov(V,W\mid Z)
 &=\E[\Cov(V,W\mid S)\mid Z]+\Cov(v(S),w(S)\mid Z)\\
 &\le L^2\Var(S\mid Z)\le L^2\sigma^2 ,
\end{align*}
where $L$ bounds both Lipschitz constants. The first inequality follows by taking two conditionally independent copies of $S$ given $Z$. Integration by parts and $U'(Z)=\E[N\mid Z]/\sigma$ now give
\[
 \partial_{st}H_\sigma\le L^2\sigma^2\E U''(Z)
 =L^2\sigma^2\E[U'(Z)^2]=L^2\E[\E(N\mid Z)^2].
\]

We claim that $\E[\E(N\mid Z)^2]\to 0$ as $\sigma\downarrow 0$ for each fixed $(s,t)$. Writing $P$ for the density of $S$ and $\varphi$ for the standard normal density, and subtracting the mean-zero integral $\int y\varphi(y)P(z)\dd y$ in the numerator of $\E(N\mid Z)$, we find
\[
 \E|\E(N\mid Z)|\le
 \int |y|\varphi(y)\|P(\cdot-\sigma y)-P\|_1\dd y\longrightarrow0
\]
by continuity of translations in $L^1$. Conditional Jensen bounds the second and fourth moments by one and three, respectively. Interpolation gives convergence of the second moment to zero. The upper bound on $\partial_{st}H_\sigma$ is thus dominated by $L^2$ and its integral over the rectangle tends to zero.

Finally $h(S+\sigma N)\to h(S)$ at each corner. The corner densities are bounded and compactly supported, so their Gaussian convolutions converge almost everywhere and admit a common bounded envelope with Gaussian tails for $0<\sigma\le1$. This also gives an integrable bound for $|Q\log Q|$. Integrating the mixed derivative on the rectangle and passing to the limit proves the assertion.
\end{proof}

\subsubsection{Transport of opposite branches}
\begin{proof}[Proof of Theorem~\ref{rect-thm:rectangle}]
First suppose both branches have bounded support. Write $Q_a,Q_b$ for their quantile functions. Starting with the uniform distribution, independently interpolate the two quantiles by
\[
 Q_{a,s}(z)=(1-s)z+sQ_a(z),\qquad
 Q_{b,t}(z)=(1-t)z+tQ_b(z),\qquad 0\le s,t\le1 .
\]
To see that the corresponding densities $a_s$ and $b_t$ remain normalized branches, recall that the quantile density $I_a(z)=a(Q_a(z))$ is nonincreasing and concave because $I_a'=(\log a)'\circ Q_a$ almost everywhere. Differentiating $Q_{a,s}$ and taking reciprocals gives
\[
 I_{a_s}=\frac{I_a}{s+(1-s)I_a}.
\]
For $s>0$, the map $y\mapsto y/(s+(1-s)y)$ is increasing and concave and fixes $1$, so $I_{a_s}$ stays concave and nonincreasing with $I_{a_s}(0+)=1$. Reading the derivative identity in reverse shows that $a_s$ (and likewise $b_t$) is log-concave, and because the two branches of $f_{s,t}=f_{p;a_s,b_t}$ meet at a common maximum of height one, $f_{s,t}$ is log-concave as well.

Now draw two independent samples $X,Y$ from $f_{s,t}$ by holding their branch indicators and uniform quantile variables fixed as $(s,t)$ varies. Then $S=X+Y$ depends affinely on $(s,t)$ and has a log-concave density, with transport velocities $V=v_s(X)+v_s(Y)$ and $W=w_t(X)+w_t(Y)$. Here $v_s$ vanishes on $[0,\infty)$ and is nondecreasing and concave on $(-\infty,0]$: writing $T(z)=-pQ_a(-z/p)$ on $[-p,0]$ (which is concave with $T'\ge 1$ and $T'(0-)=1$), at $x=(1-s)z+sT(z)$ we have
\[
 v_s(x)=T(z)-z,\qquad v_s'(x)=\frac{T'(z)-1}{1-s+sT'(z)} .
\]
The derivative decreases to zero at the mode and lies between zero and $1/s$ for $s>0$. Reflection gives the corresponding nondecreasing convex function $w_t$, which vanishes to the left of zero and has derivative at most $1/t$ for $t>0$.

\emph{Conditional covariance.} Conditional on $S=z$, the unordered pair $\{X,Y\}$ takes the form $\{z/2-r, z/2+r\}$ for a nonnegative half-gap $r=|X-Y|/2\ge 0$, so that
\[
 V=v_s(z/2-r)+v_s(z/2+r),\qquad W=w_t(z/2-r)+w_t(z/2+r).
\]
Because $v_s$ is concave, $r\mapsto v_s(z/2-r)+v_s(z/2+r)$ is nonincreasing on $[0,\infty)$, whereas convexity of $w_t$ makes $r\mapsto w_t(z/2-r)+w_t(z/2+r)$ nondecreasing. Applying Chebyshev's association inequality conditional on $S=z$ gives $\Cov(V,W\mid S)\le 0$.

\emph{Monotonicity and Lipschitz bounds for conditional means.} To verify the hypotheses on $\E[V\mid S=z]$ and $\E[W\mid S=z]$, we use the quantile coupling underlying Efron's monotonicity theorem~\cite{Efron}. When the sum increases from $z$ to $z+h$ with $h>0$, the ratio of conditional densities of $X$ on the overlap of their supports is proportional to
\[
 x\longmapsto \frac{f_{s,t}(z+h-x)}{f_{s,t}(z-x)},
\]
which is nondecreasing in $x$ by log-concavity of $f_{s,t}$; moreover, both endpoints of the conditional support shift nondecreasingly with $z$. This establishes stochastic monotonicity for $X\mid S=z$, and by symmetry for $Y\mid S=z$. Coupling $(X_z,Y_z)\sim (X,Y)\mid S=z$ with $(X_{z+h},Y_{z+h})\sim (X,Y)\mid S=z+h$ via a common uniform quantile $U\in(0,1)$ for $X$ (which automatically couples $Y=S-X$ at the complementary quantile $1-U$) gives
\[
 0\le X_{z+h}-X_z,\qquad 0\le Y_{z+h}-Y_z,\qquad (X_{z+h}-X_z)+(Y_{z+h}-Y_z)=h.
\]
Since $0\le v_s'\le 1/s$ and $0\le w_t'\le 1/t$, taking expectations shows that $z\mapsto \E[V\mid S=z]$ and $z\mapsto \E[W\mid S=z]$ are nondecreasing with Lipschitz constants at most $1/s$ and $1/t$, respectively.

Applying Proposition~\ref{affine-mix} on $[\varepsilon,1]^2$ controls the output entropy, while the input entropy $h(f_{s,t})=p h(a_s)+q h(b_t)$ cancels identically from the corner difference because it is additive in $s$ and $t$. As $\varepsilon\downarrow 0$, the interpolated quantiles and their derivatives converge to those of the uniform law on compact subintervals of $(0,1)$, so the densities converge to $1$ on $(0,1)$ and hence in $L^1$ by normalization and the common height bound; their self-convolutions then converge uniformly, and bounded support gives convergence of both entropies.

Finally, truncate each unbounded branch $a$ at $R$ and rescale to $a(m_R x)\ind_{\{0\le x\le R/m_R\}}$, where $m_R=\int_0^R a$. This preserves height and mass. Every normalized branch satisfies $a(2)\le1/2$ and $a(x)\le 2^{-x/2}$ for $x\ge2$ by monotonicity and log-concavity. The approximating densities and their self-convolutions therefore have common exponential envelopes. Dominated convergence gives the assertion as $R\to\infty$.
\end{proof}

\subsection{Global linear stability for the sum}\label{global}
Take the upper semicontinuous representative of $f$. Choose a mode, allowing a boundary mode, and normalize its position and height to $0$ and $1$. Reflect if needed so that the mass $p$ to the left is at most $q=1-p$. When $p=0$ the estimate follows from Proposition~\ref{improved}. Otherwise $f=f_{p;a,b}$ for normalized branches $a,b$. Write $x=c(a)$, $y=c(b)$ and
\[
 G(p;a,b)=\delta(f_{p;a,b})-p^2\delta(a)-q^2\delta(b).
\]
Replacing $a$ by $u$ gives a translate of $T_p b$. Its cost in total variation is exactly $p\,\TV(a,u)$. The smaller mass $p$ alone can be much larger than the deficit. We retain the factor $\TV(a,u)$ and estimate it through the entropy $x$ of that branch.

\begin{lemma}[Retaining the branch entropies]\label{join}
Put $K=93/20$, $A=q+p\log p$ and $B=p+q\log q$. Then
\begin{align}
 G(p;a,b)/\kappa&\ge pq+p(KA-q)x+q(KB-p)y,\label{gineq}\\
 \delta(f)/\kappa&\ge I(T_pb)+p(KA-1)x+\tfrac12p^2 x^2+KqBy .\label{fine}
\end{align}
In particular $G(p;a,b)\ge 2\kappa p^2 q$.
\end{lemma}
\begin{proof}
The rectangle inequality gives
\[
 G(p;a,b)\ge G(p;a,u)+G(p;u,b)-G(p;u,u).
\]
Here $G(p;u,u)=\kappa pq$. By \eqref{flowid} and $18/(25\kappa)>K$,
\[
 G(p;u,b)/\kappa\ge pq(1-y)+KqBy,\qquad
 G(p;a,u)/\kappa\ge pq(1-x)+KpAx.
\]
This proves \eqref{gineq}. Add $p^2 I(a)+q^2 I(b)$, use $I(a)\ge(1-x)^2/2$ and \eqref{Ip}, and simplify to get \eqref{fine}.
For $0<p\le 1/2$, the ratio $A/q=1+(p/q)\log p$ decreases to $1-\log 2$, ensuring $KA>q$, while integrating $-\log(1-p)\ge p$ gives $B\ge p^2/2$; consequently both $pq$ and $KqB$ are at least $2p^2 q$, which yields the final claim.
\end{proof}

In the proof of~\eqref{linear}, we split the left-branch mass at $p=0.24$. For $p\le 0.24$, the rectangle surplus $KA-1>1/L_*$ directly absorbs the total variation cost of replacing $a$ by $u$, whereas for $0.24\le p\le 1/2$ the plateau of $T_p b$ is long enough to control $\TV(T_p b,k_{\beta_0})$ explicitly and compare it with the surplus in~\eqref{fine}.
\begin{lemma}[Comparison for a long plateau]\label{arithmetic}
Put $L_*=28/25$ and $v=\e^{-1}$. For $0.24\le p\le1/2$, $z=qy$ and $\beta_0=1/0.76$,
\begin{align*}
 \TV(T_p b,k_{\beta_0})&\le 0.312-vz,\\
 0.312-vz+p\min\{x,v\}&\le L_*\,\delta(f)/\kappa.
\end{align*}
\end{lemma}
\begin{proof}
In the notation of Lemma~\ref{hazcomp}, set $m_0=\log\beta_0$. Since the plateau has mass at least $0.24$, the log hazard in hazard coordinates satisfies $\ell(t)=t$ on $[0,m_0]$, giving $D(t)=\e^{-t}-\exp[-\beta_0(1-\e^{-t})]$ on $[0,m_0]$ with maximum $1-(1+m_0)/\beta_0$. The positive part cannot increase after $m_0$ since $D'+rD=\e^{-t}(r-1)$ and $r\le1$ there. The negative-side estimate in Lemma~\ref{hazcomp} gives
\[
 \sup(-D)\le v\int_{m_0}^\infty\e^{-s}\dd\ell(s)
 =v(0.76-z)
\]
using $\int_0^\infty\e^{-s}\dd\ell(s)=1-c(T_pb)=1-z$. Adding proves the first claim since $1-0.76(1+m_0-v)<0.312$.

For the second claim use \eqref{fine} and $I(T_pb)\ge(1-z)^2/2$. It suffices to show
\[
 \frac{L_*}2(1-z)^2+(L_*KB+v)z-0.312
 \ge p\big[\min\{x,v\}+L_*(1-KA)x-L_* p x^2/2\big].
\]
The functions $B$ and $1-KA$ are convex and concave respectively. Replace them by their tangents at $1/3$ and $1/2$,
\[
 b(p)=\tfrac13+(1-p)\log(2/3),\qquad
 a(p)=1-\tfrac K2(1-\log2)+K\log2\,(p-1/2).
\]
This substitution lowers the left side and raises the right side. For fixed $x$ and $z$, the modified left side is affine in $p$ while the modified right side is convex in $p$ (as $K\log 2\ge x/2$), so it suffices to check the two endpoints $p=0.24$ and $p=1/2$. Completing the square bounds the left side from below by
\[
 \frac{L_*}2-0.312-\frac{(L_*-v-L_*K b(p))_+^2}{2L_*}.
\]
This exceeds $0.075$ at $p=0.24$ and $0.245$ at $p=1/2$. At $0.24$ we have $-0.56<a(0.24)<-0.55$, so dropping the quadratic in $x$ gives the upper bound $0.24v(1+L_*a(0.24))<0.035$ on the right. At $1/2$ the right side is at most $v/2+L_*a(1/2)^2/2<0.232$ by completing the square. These bounds use $0.3678<v<0.368$, $0.6931<\log2<0.6932$, $\log(2/3)>-0.4055$ and $m_0>0.274$.
\end{proof}

\begin{proof}[Proof of \eqref{linear} and the equality case for the sum]
Put $v=\e^{-1}$. For a normalized branch $g$, Proposition~\ref{improved} exhibits an exponential at distance at most $L_*\delta(g)/\kappa$. In the two-branch case, replacing $a$ by $u$ and translating costs at most $p\min\{x,v\}$ by Lemma~\ref{easy}. For $p\ge0.24$ the conclusion now follows from Lemma~\ref{arithmetic}. For $0<p\le0.24$ retain the entire deficit of $T_pb$ in the rectangle comparison of Lemma~\ref{join}. This gives
\[
 \frac{\delta(f)-\delta(T_pb)}{\kappa}
 \ge p^2\left(\frac{\delta(a)}\kappa-\frac12\right)+p(KA-q)x
 \ge p(KA-1)x
\]
by~\eqref{dispersion}. Using $\log 0.24=\log 0.96-2\log 2>-1.428$, we find $KA-1\ge K(0.76+0.24\log 0.24)-1>0.94>1/L_*$, so this extra deficit absorbs the cost of replacing $a$ by $u$ and yields
\[
 \inf_{k\in\calE}\TV(f,k)
 \le p\min\{x,v\}+\frac{L_*}{\kappa}\delta(T_pb)
 \le \frac{L_*}{\kappa}\delta(f).
\]
For $p>0$ strict positivity follows from Lemma~\ref{join}. When $p=0$ a zero deficit forces a constant hazard by \eqref{dispersion}, hence an exponential law. Conversely every member of $\calE$ attains equality in the entropy bound.
\end{proof}

\subsection{Information content and affine product laws}\label{extensions}

\subsubsection{A sharp bound in terms of the information content}
The log hazard and the information content of a decreasing branch are both monotone in the same coordinate. Their mean absolute differences therefore add, giving a second interpretation of the dispersion in Lemma~\ref{disp}. Let $V_f(z)=\log(\|f\|_\infty/f(z))$ and $c_f=h(f)+\log\|f\|_\infty$. The next inequality improves the affine comparison at every interior value of the mean absolute difference.

\begin{theorem}[Gini mean difference of the information content]\label{gini}
For independent copies with a log-concave density on the line put
$D_f=\E|V_f(X)-V_f(Y)|$. Then $0\le D_f\le 2c_f-c_f^2\le1$ and
\[
 J(f)\le\frac12+\frac{\kappa}{2}D_f
          -\frac{3\kappa}{40}D_f(1-D_f).
\]
Equality holds exactly for uniform laws on intervals and affine one-sided exponential laws. In particular the affine majorant joining these two endpoints has optimal slope for intercept $1/2$.
\end{theorem}
\begin{proof}
First $V_f(X)$ is a mixture of the potential distributions of the branches. On $(0,\infty)$ each branch law has density $\e^{-v}L'(v)$ by the width formula, with $L'$ nonincreasing and a possible additional atom at zero. Its survival function $P(v)$, also after mixing, satisfies $P(v+t)\le\e^{-t}P(v)$ for $v,t\ge0$. Consequently
\[
 c_f^2=2\int_0^\infty P(v)\int_v^\infty P(s)\dd s\dd v
 \le2\int_0^\infty P(v)^2\dd v.
\]
This yields $D_f=2c_f-2\int P^2\le 2c_f-c_f^2$.

Put $I_*(f)=(1-D_f)/2$ and $\Phi(t)=t+\tfrac3{10}t(1/2-t)$.
We prove the equivalent bound $\delta(f)/\kappa\ge \Phi(I_*(f))$. For a decreasing branch $g$, the two nondecreasing functions $V_g(x(t))$ and $\ell(t)$ sum identically to $t$, which gives $I_*(g)=I(g)$ because the absolute difference of two independent unit exponentials has mean one. Inequality~\eqref{hsur} together with $3\kappa/10<1/10$ then establishes the claim, with strict inequality unless $I(g)\in\{0,1/2\}$ (which forces $\ell(t)\equiv 0$ or $\ell(t)\equiv t$ since $0\le\ell'\le 1$).

For two branches let $d$ be the expected absolute difference of independent samples of their potentials and write $h_a=D_a/2$, $h_b=D_b/2$. In the notation of Lemma~\ref{join},
\[
 M:=D_f/2=p^2h_a+q^2h_b+pq d,\qquad |x-y|\le d\le x+y.
\]
For $0<p\le1/4$, keeping the entire deficit of $T_p b$ in the rectangle estimate gives
\[
 [\delta(f)-\delta(T_p b)]/\kappa\ge p(KA-1)x
 \ge \frac{23}{20}pq x.
\]
because $KA-1-23q/20$ decreases to a strictly positive value on $(0,1/4]$. Replacing $a$ by $u$ sends $h_a$ to $0$ and $d$ to $y$, so
$I_*(f)-I_*(T_p b)\le pq x$. Since $0<\Phi'\le23/20$ on $[0,1/2]$, the branch result for $T_pb$ proves the comparison, strictly if $x>0$. With $x=0$ only a uniform law can give equality since $T_p b$ has a plateau of positive mass.

Now suppose $1/4\le p\le1/2$. Since $M^2\ge p^4h_a^2+q^4h_b^2$,
\begin{align*}
 \frac{\Phi(I_*(f))-p^2\Phi(I_*(a))-q^2\Phi(I_*(b))}{pq}
 &\le 1-\frac{17}{20}d
 +\frac3{10}\left[\frac{p(1+p)}q h_a^2+\frac{q(1+q)}p h_b^2\right]\\
 &\le 1-\frac{17}{20}d+\frac{2}{15}x+\frac{7}{15}y .
\end{align*}
The last step uses $h_a^2\le x^2(1-x/2)^2\le 8x/27$ and the corresponding estimate for $b$, together with $p(1+p)/q\le3/2$ and $q(1+q)/p\le21/4$.
By \eqref{gineq} and the branch result it suffices to check
\[
 \left(KA/q-17/15\right)x+\left(KB/p-22/15\right)y
 +\frac{17}{20}|x-y|\ge0 .
\]
This piecewise linear inequality holds once verified on the three extreme rays $(1,0)$, $(0,1)$, and $(1,1)$, where $KA/q\ge K(1-\log 2)>17/15$ and
$KB/p\ge K(p/2+p^2/6)>37/60$. Finally $K(A/q+B/p)\ge2K(1-\log2)>39/15$ by convexity of $t\mapsto\sum_{n\ge2}t^{n-1}/[n(n-1)]$. Strictness holds unless $x=y=0$, giving the uniform law.
\end{proof}

\subsubsection{Product laws and the cost of dependence}\label{products}

Let $\mathcal E_d$ be the invertible affine images of $d$ independent unit exponentials and write $\delta_d(X)=d\gamma-h(X+X')+h(X)$ for an independent copy $X'$. For a vector $Z$ with a density, let $P_Z^\otimes$ denote the product of its marginal laws and $\operatorname{TC}(Z)=\KL(P_Z\Vert P_Z^\otimes)$ its total correlation. Put $C=28/(25\kappa)$.

\begin{corollary}[Dimension-free estimate for affine products]\label{product}
For a full-dimensional log-concave vector $X$ in $\R^d$ and any $Z=AX$ with $A$ invertible, one has
\begin{align*}
 \inf_{P\in\mathcal E_d}\TV(P_X,P)
 &\le \sqrt{\operatorname{TC}(Z)/2}
 + C\big[\delta_d(X)+\operatorname{TC}(Z)-\operatorname{TC}(Z+Z')\big].
\end{align*}
In particular if $X$ is an affine image of a vector of independent coordinates, the right side can be taken to be $C\delta_d(X)$, with the same coefficient as on the line.
\end{corollary}
\begin{proof}
The marginal densities are log-concave by the Pr\'ekopa--Leindler inequality. Expanding the two total correlations gives the identity
\[
 \delta_d(X)+\operatorname{TC}(Z)-\operatorname{TC}(Z+Z')
 =\sum_{i=1}^d\delta(Z_i).
\]
where each scalar argument in $\delta$ denotes its marginal density. Pinsker's inequality bounds $\TV(P_Z,P_Z^\otimes)\le\sqrt{\operatorname{TC}(Z)/2}$, and replacing the marginal factors of $P_Z^\otimes$ one at a time by the approximating exponentials from Theorem~\ref{main} costs at most $C\sum_i\delta(Z_i)$ by the triangle inequality; applying $A^{-1}$ completes the proof.
\end{proof}

The two total correlations can differ. To deduce the general reverse entropy power inequality one would still need to bound their decrease by $\sum_i\delta(Z_i)$. This issue does not occur for independent coordinates.

\section{Linear stability for the difference}\label{diff}

Because replacing $X$ by $-X$ leaves the distribution of $X-Y$ unchanged, any stability proof for the difference must determine the orientation of the approximating exponential before comparing densities. Normalizing by the Gini mean difference turns out to place both exponential orientations in a canonical quantile form whose superlevel intervals are anchored at one endpoint of $(0,1)$.

\subsection{A level-set inequality for the quantile density}
Write $\mathsf{Q}=F_X^{-1}$ for the quantile function and $\rho(u)=f(\mathsf{Q}(u))$ for the quantile density on $(0,1)$. Then $\rho$ is positive and concave, since $\rho'=(\log f)'\circ \mathsf{Q}$ almost everywhere, with a nonincreasing representative. Here $\mathsf{Q}'=1/\rho$ and all differentiations are local to the support interior. The bounded function $\rho$ extends by its one-sided limits to a nonnegative continuous concave function on $[0,1]$. Denote
\[
 z(u)=\frac{u(1-u)}{\rho(u)} .
\]
Integrating the probability that a point $x$ separates the two independent observations yields $\E|X-Y|=2\int F_X(x)(1-F_X(x))\dd x$, which in quantile coordinates becomes
\[
 d_X=2\int_0^1 z(u)\dd u,\qquad h(X)=2+\int_0^1\log z(u)\dd u.
\]
Rescale to $d_X=1$. Then $\epsilon=\epsilon(f)=1+\int_0^1\log z$. For $E$ and $-E$, respectively, $z(u)$ equals $u$ and $1-u$. In either case the value distribution of $z$ is uniform. Its superlevel intervals all meet the same endpoint of $(0,1)$.

We first work with a positive concave polynomial $\rho$ on $[0,1]$. Such a $\rho$ defines a log-concave law by integrating $\mathsf{Q}'=1/\rho$ and setting $f(\mathsf{Q})=\rho$. The approximation at the end removes this restriction.

Let $M=\max z$, and for $0<t<M$ put
\[
 S_t=\{u:z(u)>t\},\quad R(t)=|S_t|,\quad F(t)=1-R(t).
\]
Extend $F$ and $R$ to the distribution and survival functions of $z(U)$ for a uniform variable $U$ on $(0,1)$. Because $z$ vanishes at both endpoints and has only finitely many critical points, inverting $z$ on each interval of strict monotonicity shows that $F$ is absolutely continuous, as each smooth inverse on an open interval has an integrable derivative of constant sign whose integral matches its total variation.

\begin{lemma}[Number and positions of superlevel intervals]\label{excess}
For a regular value $0<t<M$, let $(a_i,b_i)$ be the $N$ components of $S_t$. Then
\begin{equation}\label{A}
 A(t):=tF'(t)-F(t)
 \ \ge\ N-1+2\sum_{i=1}^N\frac{a_i(1-b_i)}{b_i-a_i}.
\end{equation}
\end{lemma}
\begin{proof}
On any component $(a,b)$, the secant slope of $\rho$ between $a$ and $b$ equals $(1-a-b)/t$, so concavity gives $\rho'(a)\ge(1-a-b)/t\ge \rho'(b)$ and therefore
\[
 0<z'(a)\le\frac{t(b-a)}{a(1-a)},\qquad
 0<-z'(b)\le\frac{t(b-a)}{b(1-b)}.
\]
The contribution to $tF'(t)$ from this component is at least
\[
 \frac{a(1-a)+b(1-b)}{b-a}=1-(b-a)+\frac{2a(1-b)}{b-a}.
\]
Summing and using $\sum_i(b_i-a_i)=1-F(t)$ proves the result.
\end{proof}

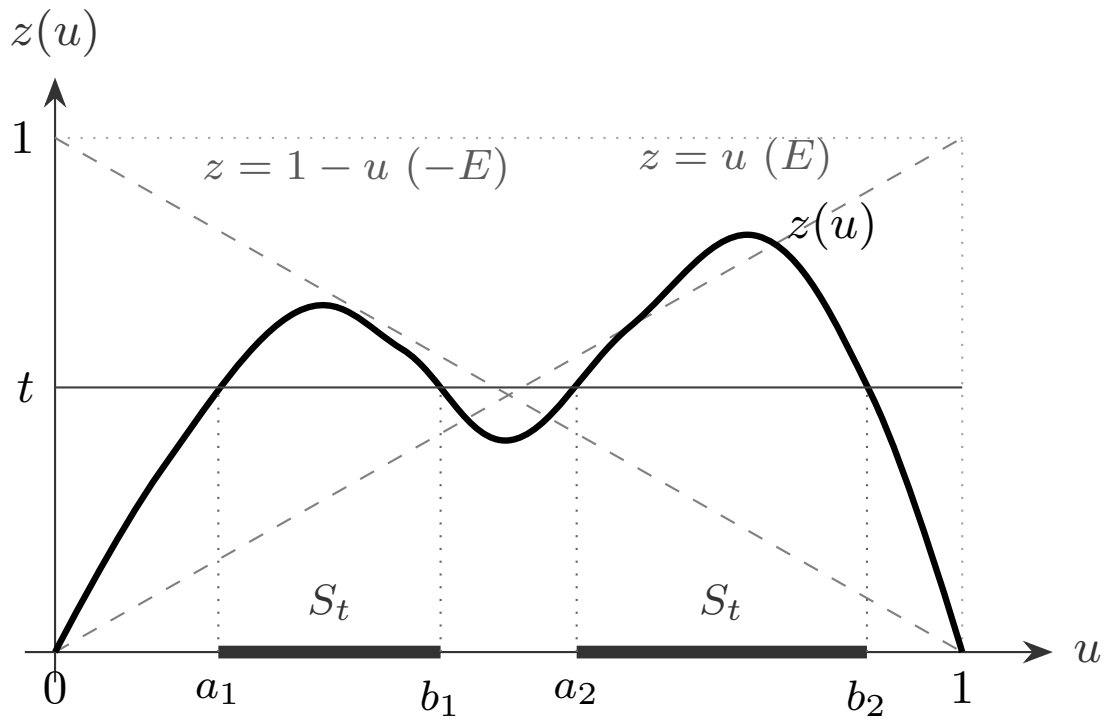
\begin{figure}[!tbp]
\centering
\begin{tikzpicture}[scale=1.0]
  \draw[-{Stealth[length=2mm]}, black!80] (-0.2,0) -- (6.6,0) node[right, font=\footnotesize] {$u$};
  \draw[-{Stealth[length=2mm]}, black!80] (0,-0.2) -- (0,3.8) node[above, font=\footnotesize] {$z(u)$};
  \draw[dotted, black!35] (6,0) -- (6,3.4);
  \draw[dotted, black!35] (0,3.4) -- (6,3.4);
  \node[below, font=\footnotesize] at (0,0) {$0$};
  \node[below, font=\footnotesize] at (6,0) {$1$};
  \node[left, font=\footnotesize] at (0,3.4) {$1$};
  \draw[dashed, black!50] (0,0) -- (6,3.4) node[pos=0.88, above left, font=\scriptsize, black!65] {$z=u$ ($E$)};
  \draw[dashed, black!50] (0,3.4) -- (6,0) node[pos=0.14, above right, font=\scriptsize, black!65] {$z=1-u$ ($-E$)};
  \draw[very thick, black]
    plot[smooth, tension=0.65] coordinates {(0,0) (0.7,1.2) (1.6,2.25) (2.3,2.0) (3.0,1.4) (3.8,2.15) (4.65,2.75) (5.4,1.7) (6,0)};
  \draw[thin, black!75] (0,1.75) -- (6,1.75);
  \node[left, font=\footnotesize] at (0,1.75) {$t$};
  \draw[line width=2.4pt, black!80] (1.08,0) -- (2.55,0);
  \draw[line width=2.4pt, black!80] (3.45,0) -- (5.37,0);
  \draw[dotted, black!60] (1.08,0) -- (1.08,1.75);
  \draw[dotted, black!60] (2.55,0) -- (2.55,1.75);
  \draw[dotted, black!60] (3.45,0) -- (3.45,1.75);
  \draw[dotted, black!60] (5.37,0) -- (5.37,1.75);
  \node[below, font=\scriptsize] at (1.08,-0.05) {$a_1$};
  \node[below, font=\scriptsize] at (2.55,-0.05) {$b_1$};
  \node[below, font=\scriptsize] at (3.45,-0.05) {$a_2$};
  \node[below, font=\scriptsize] at (5.37,-0.05) {$b_2$};
  \node[above, font=\scriptsize, black!80] at (1.82,0.08) {$S_t$};
  \node[above, font=\scriptsize, black!80] at (4.41,0.08) {$S_t$};
  \node[right, font=\footnotesize] at (4.7,2.82) {$z(u)$};
\end{tikzpicture}
\caption{Superlevel intervals $S_t=\{u:z(u)>t\}=\bigcup_{i=1}^N(a_i,b_i)$ of $z(u)=u(1-u)/\rho(u)$ compared with the two exponential baselines $z(u)=u$ and $z(u)=1-u$. Lemma~\ref{excess} penalizes both extra components ($N-1$) and gaps separating $(a_i,b_i)$ from the endpoints $0$ and $1$.}\label{fig:levelset}
\end{figure}

\subsection{Choosing the orientation}

As illustrated in Figure~\ref{fig:levelset}, the two terms on the right of~\eqref{A} penalize distinct geometric departures from a one-sided exponential: the first counts extra superlevel components beyond a single interval, while the second detects any component detached from both endpoints of $(0,1)$. Integrating~\eqref{A} against a suitable weight recovers the Gini deficit $\epsilon$.
Let $\dd\mu(t)=A(t)\dd t$ on $(0,M)$. This is a nonnegative measure by Lemma~\ref{excess}. Integration by parts, using $\int_0^1 z=1/2$, gives
\begin{align}
 \int\dd\mu&=1-M,\qquad
 \int\frac{\dd\mu(t)}t=\epsilon-\log M,\label{mass}\\
 \epsilon&=\frac1M-1+\log M+\mathcal B,\qquad
 \mathcal B=\int\left(\frac1t-\frac1M\right)\dd\mu(t).\notag
\end{align}
In particular $M\le1$ and
\begin{equation}\label{lower}
 \epsilon\ge\frac{(1-M)^2}{2M}+\mathcal B\ge0.
\end{equation}
For the first inequality use $(x-x^{-1})/2\ge\log x$ at $x=1/M$. To check \eqref{mass}, note that $\int_0^M F(t)\dd t=M-1/2$ and $\int_0^M F(t)\dd t/t=\log M-\int_0^1\log z(u)\dd u$ by layer integration.

We split the analysis at $\epsilon=0.023$. Above this threshold, the elementary one-sided bound $(1+\e^{-1})/2<30\epsilon$ already proves~\eqref{target}, while for $\epsilon\le 0.023$ the single-interval levels occupy enough measure ($m>0.718$) to lock in the orientation of $z$.

\begin{lemma}[Orientation]\label{mean}
If $\epsilon\le0.023$, then after a possible reflection of $X$ we have
\begin{equation}\label{orientation}
 \int_0^1|z(u)-u|\dd u\le 6.3\,\epsilon .
\end{equation}
\end{lemma}
\begin{proof}
First we estimate the error in the distribution of $z(U)$. Integrating $(F(t)/t)'=A(t)/t^2$ gives
\begin{equation}\label{rep}
 F(t)=\frac tM-t\int_t^M\frac{\dd\mu(v)}{v^2}.
\end{equation}
The equal means yield $\int_0^1|F(t)-t|\dd t=2\int_0^M(t-F(t))_+\dd t$. Since $1/M-1=\int \dd\mu/M$, we obtain
\begin{align}
 \int_0^1|F(t)-t|\dd t
 &\le 2\int_0^M t\int_t^M(v^{-2}-M^{-1})\dd\mu(v)\dd t \notag\\
 &=\int(1-v^2/M)\dd\mu(v)
 \le (1-M)^2+2M^2\mathcal B\le2\epsilon .\label{law}
\end{align}
Here $M-v^2/M\le 2M^2(1/v-1/M)$.

We now estimate the effect of moving the intervals to the right endpoint. Put $B=\int R(t)\dd\mu(t)$. By \eqref{rep},
\begin{align*}
 B&=\int t(1/t-1/M)\dd\mu(t)+\iint_{t<v}\frac{t}{v^2}\dd\mu(t)\dd\mu(v)\\
 &\le M\mathcal B+\frac{(1-M)^2}{2M}+(1-M)\mathcal B
 \le\epsilon .
\end{align*}
since $t/v^2\le 1/M+(1/v-1/M)$ for $0<t<v<M$ and $\mu$ is atomless.

Let $\Sigma$ be the set of regular levels whose superlevel set is a single interval $S_t=(a(t),1-b(t))$, set $m=|\Sigma|$ and $n=M-m$, and split $B=B_1+B_2$ into the contributions of $\Sigma$ and $(0,M)\setminus\Sigma$. Since $A\ge 1$ on every regular level outside $\Sigma$, we have $n\le 1-M$, the integral of $R$ outside $\Sigma$ is at most $B_2$, and
\[
 \mathcal B\ge\int_{M-n}^M(1/t-1/M)\dd t\ge\frac{n^2}{2M^2}
\]
because the integrand is decreasing. By \eqref{lower} this gives
\[
 \epsilon\ge\frac{(1-M)^2+n^2}{2M}
 \ge\frac{(1-m)^2}{4M}\ge \frac{(1-m)^2}{2(1+m)}.
\]
where $2M\le 1+m$ follows from $n\le 1-M$; in particular, $\epsilon\le 0.023$ forces $m>0.718$.

Put $L=\int_\Sigma a(t)\dd t$ and $H=\int_\Sigma b(t)\dd t$. Then
\[
 L+H=\int_\Sigma F(t)\dd t\ge m-\tfrac12,\qquad
 LH\le m\int_\Sigma a(t)b(t)\dd t\le m B_1/2.
\]
The product bound uses positive covariance of the two nondecreasing endpoint distances under uniform measure on $\Sigma$, followed by \eqref{A}. Replacing $X$ by $-X$ interchanges them. We may take $H\le L$, whence
\[
 H\le \frac{B_1}{1-1/(2m)+\sqrt{(1-1/(2m))^2-2B_1/m}}
 \le 2.15 B_1 ,
\]
using $m>0.718$ and $B_1\le0.023$.

On $\Sigma$, the symmetric difference of $S_t$ with $(F(t),1)$ has length at most $2b(t)$. On the remaining levels the length is at most $2R(t)$. Comparing with $(t,1)$ by \eqref{law} and integrating gives
\[
 \int_0^1|z(u)-u|\dd u
 =\int_0^1 |S_t\mathbin{\triangle}(t,1)|\dd t
 \le 2H+2B_2+2\epsilon\le6.3\,\epsilon .
\]
\end{proof}

\subsection{Recovering the input density}
We keep the orientation in Lemma~\ref{mean}. Put
\[
 r(u)=\frac{z(u)}u=\frac{1-u}{\rho(u)},\qquad
 A_0=\int_0^1(1-r(u))_+\dd u.
\]
The ratio $r$ is nonincreasing, since $\rho$ is concave and nonnegative at one. Also $z(u)/(1-u)=u/\rho(u)$ is nondecreasing. The first monotonicity gives
\begin{equation}\label{a0}
 A_0\le 2\int_0^1 u(1-r(u))_+\dd u
     =\int_0^1|z(u)-u|\dd u,
\end{equation}
by positive covariance and equality of means. We will compare the quantiles on the part where $r$ is bounded from above. For this we need a bound on the upper tail of $\log r$.

\begin{lemma}[Control of the logarithmic tail]\label{log}
For $\epsilon\le0.023$ we have
\[
 \int_0^1(\log r)_+\dd u\le \epsilon+2.4\int_0^1|z(u)-u|\dd u .
\]
\end{lemma}
\begin{proof}
Since $\int_0^1\log r(u)\dd u=\epsilon$, it suffices to bound the negative part. Let $s$ be the first point where $r(s)=1/2$ (which exists since $r(1)=0$ and $\int_0^1 ur(u)\dd u=1/2$). By~\eqref{a0}, $1-s\le 2A_0\le 12.6\epsilon$; the condition $\epsilon\le 0.023$ therefore keeps $s>0.71$, which uniformly bounds the comparison constants on both $(0,s)$ and $(s,1)$. On $(0,s)$ we have
\[
 \int_0^s(-\log r)_+\dd u
 \le 2\log 2\int_0^s(1-r)_+\dd u
 \le\frac{2\log 2}s\int_0^s 2u(1-r)_+\dd u
\]
by convexity of $-\log r$ on $[1/2,1]$ as a function of its argument and monotonicity of $(1-r)_+$. On $(s,1)$, monotonicity of $u/\rho(u)$ gives $r(u)\ge s(1-u)/(2u(1-s))$. Consequently
\[
 \int_s^1(-\log r)_+\dd u
 \le (1+\log(2/s))(1-s)
 \le \frac{2(1+\log(2/s))}{1+s}\int_s^1 2u(1-r)_+\dd u,
\]
using $(1-r)_+\ge 1/2$ there. Both coefficients are less than $2.4$ for $s>0.71$. The result follows by \eqref{orientation} and the equality in \eqref{a0}.
\end{proof}

\begin{proof}[Proof of \eqref{target} for polynomial quantile densities]
For $\epsilon>0.023$, condition on the heavier side of a mode, with mass $w\ge1/2$. Its conditional density becomes a normalized branch after an affine change. The conditional density is within $\e^{-1}$ of an affine exponential by Lemma~\ref{easy}. By convexity of total variation,
\[
 t(f)\le1-w+w/\e\le(1+\e^{-1})/2<30\epsilon .
\]
bounding the total variation on the complementary branch by one.

For $\epsilon\le0.023$ choose $p=|\{u:r(u)>2\}|$. It is less than one by $\int ur(u)\dd u=1/2$. Let $Y_0=b+E$ have quantile $\mathsf{Q}_{Y_0}(u)=b-\log(1-u)$ with $\mathsf{Q}_{Y_0}(p)=\mathsf{Q}(p)$, interpreting the left endpoint by continuity. Both laws give mass $p$ to the part below $\mathsf{Q}(p)$. Above this point set
\[
 D(u)=1-u-\exp[-\mathsf{Q}(u)+b].
\]
Then $D(p)=0$ and $D'+\mathsf{Q}'D=r-1$. Consequently
\[
 \int_p^1 \mathsf{Q}'(u)|D(u)|\dd u\le\int_p^1|r-1|\dd u
\]
by integrating $(|D|)'+\mathsf{Q}'|D|\le |r-1|$. The absolute density difference on the upper part of the support of $X$ integrates to $\int_p^1|D'|$. The additional exponential tail above the finite endpoint $\mathsf{Q}(1)$ has mass $|D(1)|$. Keeping the terminal term in the same differential inequality gives
\[
 \int_p^1|D'|\dd u+|D(1)|\le2\int_p^1|r-1|\dd u .
\]
It follows that
\begin{align*}
 \TV(\Law(X),\Law(Y_0))
 &\le p+\int_p^1|r-1|\dd u\\
 &\le A_0+\frac1{\log2}\int_0^1(\log r)_+\dd u\\
 &\le \frac{\epsilon}{\log2}+
      \left(1+\frac{2.4}{\log2}\right)6.3\,\epsilon<30\epsilon
\end{align*}
for $\epsilon>0$, with the non-strict version valid at zero. In the second line we used $(r-1)_+\le(\log r)_+/\log2$ for $r\le2$, and $\log r\ge\log 2$ on the discarded part.
\end{proof}

\begin{proof}[Passage to general densities and equality in \eqref{target}]
Approximate $\rho$ by its Bernstein polynomials shifted up by $1/n$. These approximants are strictly positive concave polynomials converging uniformly to $\rho$, because their second derivatives are nonnegative weighted averages of the nonpositive second differences of $\rho$ on the grid. For all sufficiently large $n$, concavity and the positive value at $1/2$ yield a uniform upper bound and a lower bound of the form $c\min(u,1-u)$ with $c>0$, so both $d_{X_n}$ and $h(X_n)$ converge by dominated convergence; because~\eqref{target} is affine invariant, the approximants need not be rescaled.

Matching the medians of the approximants to that of $X$ and integrating the reciprocal quantile densities gives locally uniform convergence of the quantiles on $(0,1)$, so their inverses converge at every interior point of the support of $f$ and $f_n\to f$ pointwise there. Since $\min(f_n,f)\le f$, dominated convergence gives $\TV(f_n,f)\to 0$, and Lipschitz continuity of $t(\cdot)$ passes~\eqref{target} to the limit. Finally, $\calE$ is closed under total variation convergence to a nondegenerate density (passing to a subsequence of fixed orientation and inspecting two distinct interior quantiles fixes a nonzero scale and finite shift). Direct calculation gives $\epsilon(f)=\delta_-(f)=0$ on $\calE$, while conversely vanishing of either deficit forces $t(f)=0$ and hence $f\in\calE$.
\end{proof}

The Gini mean difference also bounds the standard deviation from below for log-concave laws~\cite[Proposition~4.5]{Mohammed}. This comparison turns \eqref{target} into a stability result for the theorem of Melbourne, Nayar and Roberto~\cite{MNR} on minimum entropy at fixed variance.

\begin{corollary}[Stability at fixed variance]\label{variance}
For $\sigma^2=\Var X$ one has
\[
 t(f)\le 30\,\epsilon(f)\le 30\big(h(X)-1-\log\sigma\big).
\]
The variance deficit vanishes precisely on $\calE$, and the power one is optimal.
\end{corollary}
\begin{proof}
Set $Z=|X-Y|$. By Pr\'ekopa's theorem~\cite{Prekopa}, the density of $X-Y$ is even and log-concave, so the survival function $P$ of $Z$ is log-concave on $[0,\infty)$ with $P(0)=1$. Concavity of $\log P$ then implies $P(x+y)\le P(x)P(y)$ for all $x,y\ge 0$ (including when $P(x+y)=0$), and integrating gives
\[
 \sigma^2=\tfrac12\E Z^2=\int_0^\infty tP(t)\dd t
 =\int_0^\infty\!\int_0^\infty P(x+y)\dd x\dd y
 \le(\E Z)^2=d_X^2.
\]
The inequality and equality cases now follow from Theorem~\ref{main} and $d_X=\sigma$ on $\calE$. Optimality of the power one is established in Proposition~\ref{plateautest} below.
\end{proof}

\section{Sharpness and the reverse modulus}\label{sharp}

Two simple perturbations of the unit exponential govern the extremal scaling for both sums and differences: flattening the density on a short interval near its mode produces the smallest possible order of the deficits (confirming optimality of the linear exponent), whereas truncating the far tail achieves the largest possible order.

\subsection{A flat interval at the mode}

\begin{proposition}\label{plateautest}
Let $p\downarrow0$, $q=1-p$ and
\[
 f_p(x)=(T_p e)(x)=\exp[-(x-p)_+/q]\ind_{\{x\ge0\}}.
\]
Then
\begin{equation}\label{asympt}
 t(f_p)\sim\delta_+(f_p)\sim\epsilon(f_p)\sim\delta_-(f_p)\sim p^2/2.
\end{equation}
\end{proposition}

\begin{proof}
Compare $f_p$ with the exponential $k_\lambda$ of rate $\lambda=1/q$ on the same half-line. The densities cross at $(\log\lambda)/\lambda<p$, giving
\[
 \TV(f_p,k_\lambda)=1-(1+\log\lambda)/\lambda=p^2/2+O(p^3).
\]
For a fixed rate, aligning the left endpoints maximizes overlap by intersecting superlevel intervals at each height. Reflected exponentials stay a positive distance from $e$. A right endpoint below 2 loses the entire tail beyond 2, and a right endpoint at least 2 makes the mass on $[1,2]$ at least that on $[0,1]$. Since $f_p\to e$, we need only consider $k_\beta$ with the same left endpoint and error at most $\TV(f_p,k_\lambda)$. Comparing survival probabilities at 1 gives $|\e^{-\beta}-\e^{-\lambda}|=O(p^2)$, hence $\beta=\lambda+O(p^2)$. The discrepancy on $[0,p]$ is $1-\e^{-\beta p}-p=p^2/2+O(p^3)$. This proves the claim for $t(f_p)$.

For the sum, $D_0(f_p)-\KL(f_p\Vert f_p*f_p)$ is the average over $x\sim f_p$ of the Jensen gaps $\log\E\e^Z-\E Z$, where
\[
 Z=V(x)-V(A)-V(x-A),\qquad V(x)=(x-p)_+/q,\quad A\sim\mathrm{Unif}[0,x].
\]
Since $0\le Z\le p/q$, Taylor's formula bounds each gap by $O(p^2)$. Equation~\eqref{exder} gives $S(f_p)=(1-\gamma)p+O(p^2|\log p|)$. Inserting this in \eqref{flowid} yields
\[
 \delta_+(f_p)=(\kappa/2+1-\gamma)p^2+O(p^3|\log p|)
             =p^2/2+O(p^3|\log p|).
\]

For the difference let $X,Y$ have density $f_p$. The survival function is $1-x$ on $[0,p]$ and $q\exp[-(x-p)/q]$ on $[p,\infty)$. Integration gives $h(X)=q$, $\E X=q+p^2/2$ and $d_X=q+p^3/3$. Consequently
\[
 \epsilon(f_p)=p^2/2+O(p^3),\qquad
 \KL(f_p\Vert k_\lambda)=p+\log q+p^2/(2q)=O(p^3).
\]
Subtraction maps $k_\lambda\otimes k_\lambda$ to $L_q$. Using~\eqref{lap}, minimizing over the Laplace scale, and applying data processing gives
\[
 0\le\delta_-(f_p)-\epsilon(f_p)=\KL(\Law(X-Y)\Vert L_{d_X})
 \le \KL(\Law(X-Y)\Vert L_q)\le2\KL(f_p\Vert k_\lambda).
\]
This establishes~\eqref{asympt}. Integrating directly also gives $\Var X=q^2+p^3/3-p^4/4$, so $h(X)-1-\tfrac12\log\Var X=p^2/2+O(p^3)$, confirming that the linear exponent in Corollary~\ref{variance} is likewise optimal.
\end{proof}

\subsection{A uniform bound and a matching truncation}

We must compare the entropy changes at the input and the output. Bounding their absolute values separately would count the cost of removing the same tail more than once. We therefore keep the signed contributions of the parts on which the two input densities disagree.

\begin{proof}[Proof of Theorem~\ref{modthm}]
By affine invariance it suffices first to compare $f$ with the standard exponential. Let $t=\TV(f,e)>0$ be small. Here $e$ denotes the unit exponential density. We use the uniform bounds
\begin{equation}\label{modenv}
 \|f\|_\infty\le 3,\qquad f(x)\le C\e^{-(2/3)|x|},\qquad
 \int_{x<0} f(x)(-\log f(x))_+\dd x=O(t).
\end{equation}
\emph{Uniform tail bounds.} We verify the three estimates in~\eqref{modenv} in turn for sufficiently small $t>0$.
\begin{enumerate}
\item \emph{Peak bound.} Normalizing each side of a mode as in Subsection~\ref{global} and applying $Q(1)\le \e^{-1}$ shows that an interval $I$ of length $1/\|f\|_\infty$ around the mode carries mass at least $1-\e^{-1}$. Since $e\le 1$, comparing masses on $I$ yields $1-\e^{-1}\le 1/\|f\|_\infty + t$, which forces $\|f\|_\infty\le 3$ for small $t$.
\item \emph{Exponential envelope.} Because $\TV(f,e)=t$, averaging $f$ on $[0,4t]$, $[8,9]$, and $[-1,-1/2]$ produces points $x_0\in[0,4t]$ (in the interior of the support of $f$), $x_+\in[8,9]$, and $x_-\in[-1,-1/2]$ such that
\[
 f(x_0)\ge \tfrac12,\qquad f(x_+)\le 2\e^{-8},\qquad f(x_-)\le 2t.
\]
Concavity of $\log f$ bounds the tail slopes beyond $x_+$ and below $x_-$ by the secant slopes through $x_0$, yielding $f(x)\le C\e^{-(2/3)|x|}$ uniformly for all $x\in\R$ (and zero values off the support interval satisfy the same upper bound).
\item \emph{Negative-side entropy tail.} Let $w=\int_{-\infty}^{x_0} f(x)\dd x\le 5t$, and let $p(x)=f(x)\ind_{\{x\le x_0\}}/w$ be the normalized restriction. Splitting any log-concave density $p$ at a mode and using $c\le 1$ on each branch gives $h(p)+\log\|p\|_\infty\le 1$. Since $\|p\|_\infty\ge f(x_0)/w\ge 1/(2w)$, it follows that $\int_{-\infty}^{x_0} f(-\log f)\le w(1-\log(1/2))=O(t)$; combining this with $\log f\le \log 3$ establishes the third bound in~\eqref{modenv}.
\end{enumerate}

\emph{Comparison of the common parts.} Write $m=\min(f,e)$, $P=(f-m)/t$ and $Q=(e-m)/t$ in this proof only. For two densities $l_1,l_2$ and any common subdensity $b$ of mass $1-\eta$, the entropy difference satisfies
\[
 h(l_1)-h(l_2)\le
 \int(l_1-b)(-\log l_1)-\int(l_2-b)(-\log l_2)+\eta.
\]
which follows from $\int b\log(l_2/l_1)\le\int(l_2-l_1)_+\le\eta$. Because $-\log f(x)\le x$ wherever $P(x)>0$ on $(0,\infty)$, applying this bound to $(f,e)$ together with~\eqref{modenv} gives
\begin{equation}\label{inpmod}
 h(f)-h(e)\le t\E_P X_+-t\E_Q X+O(t).
\end{equation}

Let $F,G$ be the corresponding output densities from $f,e$, with the same sign. Their common subdensity induced by $m\otimes m$ has mass $(1-t)^2$. Denote it by $b$. The explicit gamma and Laplace densities give $-\log G\ge0$ and, for $x,y>0$,
\[
 -\log G(x\pm y)\le x+y+(-\log y)_++\log2 .
\]
Bounding $e\otimes e-m\otimes m\le t(Q\otimes e+e\otimes Q)$ and using exchange symmetry therefore yields $\int(G-b)(-\log G)\le 2t\E_Q X+O(t)$. In the opposite direction, convolving~\eqref{modenv} gives $F(z)\le C'\e^{-3|z|/5}$; expanding $f\otimes f-m\otimes m$, the two cross terms pairing $tP$ with $m$ contribute equally (using symmetry of $F$ in the difference case), so $|x\pm y|\ge x_+-|y|$ and the uniform first-moment bound on $m$ yield
\[
 \int(F-b)(-\log F)\ge \tfrac65 t(1-t)\E_P X_+-O(t).
\]
where the quadratic term $t^2 P\otimes P$ contributes at most $t^2\log 3$ on the negative side. Applying the subdensity entropy comparison to $(G,F)$ and combining with~\eqref{inpmod} then gives
\[
 \delta_\pm(f)=h(G)-h(F)+h(f)-h(e)
 \le t\E_Q X+O(t)\le t\log(1/t)+O(t).
\]
The last step uses $\PP_Q(X>x)\le\min(1,\e^{-x}/t)$ for $x\ge0$. Taking approximating exponentials with distances decreasing to $t(f)$ proves the upper bound.

\emph{A matching example.} For the lower bound take the exponential conditioned to lie in $[0,a]$, with $a=\log(1/t)$, so its distance to $e$ is $t$. Denote this density again by $f$. Then $h(f)=1+\log(1-t)-at/(1-t)$. For the sum put $S=X+Y$. Since $G(s)=s\e^{-s}$ on $s>0$,
\[
 h(F)\le-\E\log G(S)=2-2at/(1-t)-\E\log S .
\]
This last expectation differs from its unconditioned value $1-\gamma$ by $O(t\log a)$ as $a\to\infty$, because the excluded event has probability at most $2t$ and, conditional on one summand exceeding $a$, the sum behaves as $a$ plus a unit-rate gamma variable of shape two; consequently $\delta_+(f)\ge at-O(t\log a)$. For the difference, integrating twice the product of the distribution and survival functions gives
\[
 \E|X-Y|=\frac{1-2at-t^2}{(1-t)^2}.
\]
Comparison with the Laplace density of this mean absolute value gives $h(F)\le1+\log(2\E|X-Y|)$, so $\delta_-(f)\ge at-O(t)$. This proves both asymptotic equivalents.
\end{proof}

\section{The sharp fixed-mass gluing profile}\label{profile}
Whereas Lemma~\ref{join} retained only enough of the gluing remainder $G(p;a,b)$ to control total variation, we now fix the mass split $(p,q)$ and determine the exact minimum of $G(p;a,b)$ over all pairs of normalized branches. Subtracting the weighted branch deficits $p^2\delta(a)+q^2\delta(b)$ alters the variational problem, because a branch with a large individual deficit can still minimize the gluing remainder.
    
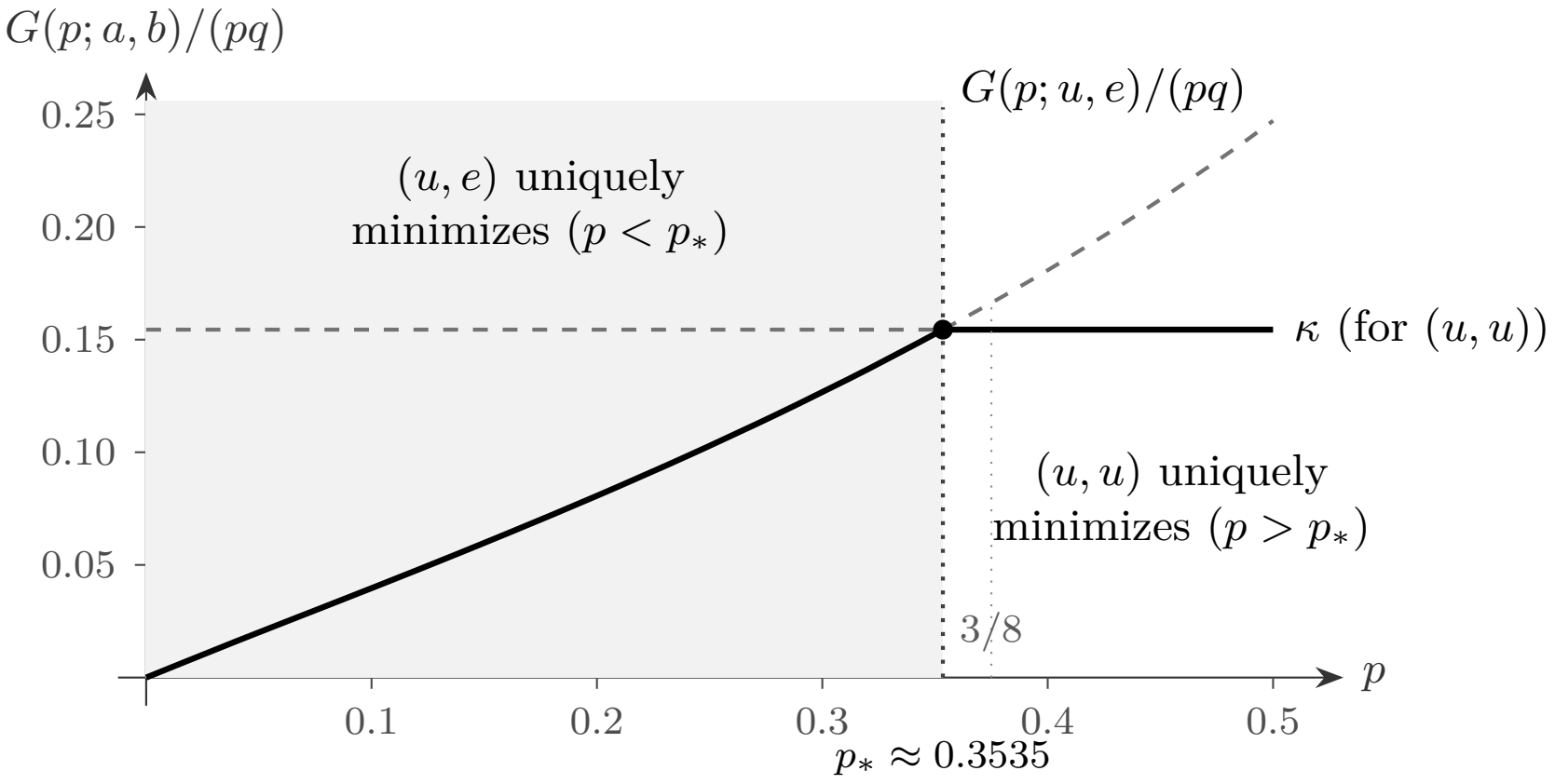
\begin{figure}[!tbp]
\centering
\begin{tikzpicture}[scale=1.0]
  \draw[-{Stealth[length=2mm]}, black!80] (-0.2,0) -- (8.5,0) node[right, font=\footnotesize] {$p$};
  \draw[-{Stealth[length=2mm]}, black!80] (0,-0.2) -- (0,4.3) node[above, font=\footnotesize] {$G(p;a,b)/(pq)$};
  \foreach \p/\px in {0.1/1.6, 0.2/3.2, 0.3/4.8, 0.4/6.4, 0.5/8.0} {
    \draw[black!70] (\px,0) -- (\px,-0.08) node[below, font=\scriptsize] {$\p$};
  }
  \foreach \v/\vy in {0.05/0.8, 0.10/1.6, 0.15/2.4, 0.20/3.2, 0.25/4.0} {
    \draw[black!70] (0,\vy) -- (-0.08,\vy) node[left, font=\scriptsize] {$\v$};
  }
  \fill[black!5] (0,0) rectangle (5.656,4.1);
  \draw[dashed, thick, black!55] (0,2.471) -- (5.656,2.471);
  \draw[very thick, black] (5.656,2.471) -- (8.0,2.471) node[right, font=\footnotesize] {$\kappa$ (for $(u,u)$)};
  \draw[very thick, black]
    plot[smooth] coordinates {
      (0.000,0.000) (0.640,0.258) (1.280,0.509) (1.920,0.762)
      (2.560,1.022) (3.200,1.291) (3.840,1.573) (4.480,1.871)
      (5.120,2.188) (5.656,2.471)
    };
  \draw[dashed, thick, black!55]
    plot[smooth] coordinates {
      (5.656,2.471) (6.000,2.661) (6.400,2.893) (7.040,3.290)
      (7.680,3.723) (8.000,3.955)
    };
  \node[above left, font=\footnotesize] at (7.95,3.88) {$G(p;u,e)/(pq)$};
  \draw[dotted, thick, black!75] (5.656,0) -- (5.656,4.05);
  \fill[black] (5.656,2.471) circle (2pt);
  \node[below, font=\scriptsize] at (5.656,-0.32) {$p_*\approx 0.3535$};
  \draw[dotted, black!45] (6.0,0) -- (6.0,2.661);
  \node[above, font=\scriptsize, black!65] at (6.0,0.05) {$3/8$};
  \node[font=\footnotesize, align=center] at (2.8,3.35) {$(u,e)$ uniquely\\minimizes ($p<p_*$)};
  \node[font=\footnotesize, align=center] at (7.35,1.25) {$(u,u)$ uniquely\\minimizes ($p>p_*$)};
\end{tikzpicture}
\caption{Normalized gluing remainders $G(p;u,e)/(pq)$ and $G(p;u,u)/(pq)=\kappa$ for $p\in(0,1/2]$. The lower envelope (solid curve) is the exact minimum $\min_{a,b}G(p;a,b)/(pq)$ of Theorem~\ref{prof:main}, which transitions sharply at $p_*\approx 0.3535$ from $(u,e)$ to $(u,u)$. The dotted mark at $p=3/8$ corresponds to the proof cutoff $R=3/5$.}\label{fig:transition}
\end{figure}

Recall that $e$ and $u$ are the unit exponential and uniform densities on their respective supports. Set $a_0=1-\gamma$. Use limiting values at zero in all expressions containing $r\log r$. Set
\[
 d=\frac r{1+r},\qquad w=\frac1{1+r},\qquad
 s_g(r)=(1+r)S(T_dg).
\]
\begin{theorem}[Sharp gluing profile]\label{prof:main}
For $0<p\leq q=1-p$ and $R=p/q$,
\[
 \min_{a,b}G(p;a,b)=\min\left\{\kappa pq,\,
                2q^2\int_0^R s_e(r)\dd r\right\}.
\]
There is a unique $R_*\in(1/3,3/5)$ satisfying
$\int_0^{R_*}s_e(r)\dd r=\kappa R_*/2$.
For $R<R_*$ the unique minimizing pair is $(u,e)$, and for $R>R_*$
it is $(u,u)$. At $R=R_*$ precisely these two pairs minimize.
For $p>q$ interchange the branches and the masses. As the smaller mass tends to zero,
\[
 \min_{a,b}G(p;a,b)=(1-\gamma)p^2+O(p^3|\log p|)
 \qquad (p\downarrow0).
\]
\end{theorem}
Figure~\ref{fig:transition} displays the two competing normalized remainders and the transition at $p_*$. The main step is the integrated chord inequality

\begin{equation}\label{prof:A}
 \int_0^R s_g(r)\dd r\geq h(g)\int_0^R s_e(r)\dd r
 \qquad (0<R\leq3/5),
\end{equation}
strict if $0<h(g)<1$. Put $c=h(g)$ and write
\[
 M_g=\frac{1-D_0(T_dg)}w,\qquad
 F_g=M_g-cM_e,\qquad
 B_g=\frac{D_0(T_dg)-\KL(T_dg\Vert T_dg*T_dg)}w.
\]
These are functions of $r$, and $s_g=M_g-a_0c+B_g$.
We first bound $F_g$, the gap in the chord inequality, from below. We then
use it to recover the Jensen gap $B_e$ at the exponential endpoint.

We apply the curvature estimate in Corollary~\ref{width-strengthened}.
For $T_dg$ the entropy is $wc$. Jensen's inequality for the
width mixture therefore yields
\begin{equation}\label{prof:B}
 F_g(r)\geq\int F_{g_t}(r)\dd\pi(t)
                  +\frac{w}{20}\Var_\pi(c_t).
\end{equation}

The cutoff $R=3/5$ is chosen just above the transition point $R_*$. For $R\ge 3/5$, the cruder chord bound $s_0$ already exceeds $\kappa R/2$, whereas on $(0,3/5]$ the quadratic chord surplus proved below dominates the Jensen-gap loss at the exponential endpoint.

\subsection{An integrated quantitative chord for the truncated family}

\begin{proposition}[Integrated quantitative chord bound]\label{prof:lem-chord}
For every normalized branch $g$ with $c=h(g)\in(0,1)$ and every $0<R\le 3/5$,
\begin{equation}\label{prof:C}
 \int_0^R F_g(r)\dd r>\frac4{125}R c(1-c).
\end{equation}
\end{proposition}
\begin{proof}
By Theorem~\ref{canon-thm:canonical}, $F_{g_t}$ is concave in $c_t$ with zero endpoint
values. We use the single interior point $T=\log4$, with
\[
 \alpha=3/4,\quad \beta=1/4,\quad B=T/\alpha,\quad
 C=c_T=1-\beta B,\quad m=\alpha-C=\beta(B-1).
\]
In particular $1<B<2$, $C<\alpha^2$, $m<0.22$ and
$\max(C,1-C)<0.54$.

For $g_t(z)=\e^{-\alpha_t z}\ind_{[0,t/\alpha_t]}(z)$, \eqref{canon-eq:D0physical} becomes
\[
 M_{g_t}(r)=1+r\log r-(1+r)\log(1+r)
 +\int g_t(z)\left[\log(r+z)+\frac{\alpha_t rz}{r+z}\right]\dd z.
\]
The endpoint parameters are $\alpha_0=0$ and $\alpha_\infty=1$.
At $r=0$,
\[
 F_{g_T}(0)=1+\log B-B\sum_{n\geq0}\frac{(-T)^n}{n!(n+1)^2}
             -(1-\gamma)C>0.023 .
\]
using $1.38629<T<1.38630$, $\log B>0.6142$, $C<0.538$, $\gamma>0.577$, and the upper bound $1.3635$ obtained by truncating the alternating sum at $n=6$.

Write $\Delta=g_T-Ce-(1-C)u$ and
$K_r(z)=\log(1+r/z)+r^2/(r+z)^2$.
Subtracting the endpoint formulas and integrating by parts gives
\begin{equation}\label{prof:D}
 F_{g_T}(r)-F_{g_T}(0)=\int_0^\infty\Delta(z)K_r(z)\dd z+
                     \frac{rmB}{(1+r)(B+r)} .
\end{equation}
since $\Delta'=-(\alpha g_T-Ce)+(1-C)\delta_1-\beta\delta_B$ on $(0,\infty)$, whose two point masses produce the rational boundary term in~\eqref{prof:D}.

Since $\int\Delta=0$, replace $K_r$ by $K_r-K_r(B)$ in the integral.
The resulting integrand is nonnegative on $(1,\infty)$ because $K_r$
decreases and $\Delta$ has signs $+,-$ on $(1,B),(B,\infty)$.
On $(0,1)$ one has $\Delta(z)\geq-mz$ since
$\alpha\e^{-\alpha z}-C\e^{-z}$ decreases by $C<\alpha^2$.
Combining these bounds shows that~\eqref{prof:D} is at least $m[P_1(r)-P_2(r)]$, where $P_1(r)=rB/[(1+r)(B+r)]$ and
\begin{align*}
 P_2(r)&=\int_0^1 z[K_r(z)-K_r(B)]\dd z\\
 &=\frac12\left[\log\frac{1+r}{1+r/B}+r+r^2\log(1+1/r)\right]
     -\frac{r^2}{1+r}-\frac{r^2}{2(B+r)^2}.
\end{align*}
For the estimate $P_2-P_1\leq r^2/5$, apply $\log(1+x)\leq x$
to the first logarithm. This yields
\[
 \frac{P_2-P_1}{r}\leq\frac r2\log(1+1/r)-
 \frac{B(1+r^2)+r^3+r^2+2r}{2(B+r)^2(1+r)}.
\]
The fraction decreases with $B$ and at $B=2$ it is at least
$1/5$ because $2-6r+5r^2+3r^3>0$.
The concave function $r\log(1+1/r)$ lies below its tangent
at $1/2$, hence below $1/3+13r/30$ using $\log3<1.1$.
This proves the estimate for $r\leq3/5$.

We conclude that
\[
 \frac1R\int_0^R F_{g_T}(r)\dd r
 \geq0.023-0.22 R^2/15\geq0.01772
 >\frac4{125}\max(C,1-C).
\]
Concavity in $c_t$ and the zero endpoint values give
\eqref{prof:C} for every interior truncated branch, since
$\min\{c_t/C,(1-c_t)/(1-C)\}\geq c_t(1-c_t)/\max(C,1-C)$.
Integrate \eqref{prof:B} and use
$\log(1+R)/(20R)\geq1/[10(2+R)]>4/125$
together with $\E_\pi[c_t(1-c_t)]+\Var_\pi(c_t)=c(1-c)$.
This proves~\eqref{prof:C}, including strictness for nontrivial
mixtures of the two endpoints.
\end{proof}

\subsection{Recovery of the Jensen gap at the exponential endpoint}

\begin{proposition}[Jensen-gap recovery and integrated surplus]\label{prof:lem-jensen}
For every normalized branch $g$ with $c=h(g)\in[0,1]$ and every $0\le r\le 3/5$,
\begin{equation}\label{prof:jensen-pt}
 B_g(r)\ge cB_e(r)-\frac{113}{432}r^2 c(1-c).
\end{equation}
Consequently, for every $0<R\le 3/5$,
\begin{equation}\label{prof:surplus}
 \int_0^R\big(s_g(r)-c s_e(r)\big)\dd r
 \ge \frac{11}{18000}R c(1-c),
\end{equation}
which establishes~\eqref{prof:A} with strict inequality whenever $0<c<1$.
\end{proposition}
\begin{proof}
For a function $k$ on an interval with uniform probability put
$\mathcal J(k)=\log\E\e^k-\E k$.
At $x=d+wz$, with $z$ in the interior support of $g=\e^{-V}$,
use symmetry about $x/2$ in the convolution and rescale by $w$.
Writing $b_z=(r+z)/2$ and using the fact that the plateau contributes zero gap, we obtain
\[
 B_g(r)=\int g(z)\mathcal J(k_V)\dd z,\qquad
 k_V(y)=V(z)-V((z-y)_+)-V((y-r)_+),\quad
 0\le y\le b_z.
\]
For the exponential, $k_*(y)=\min(y,m_z)$ with $m_z=\min(r,z)$.
By convexity of $V$, $k_V$ is nondecreasing, and $k'_V(y)=V'(z-y)$
almost everywhere on $(0,m_z)$. The potential is Lipschitz on $[0,z]$ for every such $z$, by monotonicity and a finite supporting slope to the right of $z$.

Let $A_z(y)$ be the uniform distribution function on $[0,b_z]$
minus the distribution function of its $\e^{k_*}$-tilt.
It is nonnegative. The supporting plane inequality for the convex
functional $\mathcal J$, followed by integration by parts, yields
\[
 \mathcal J(k_V)-\mathcal J(k_*)\geq\int_0^{b_z} A_z(y)(k_V'-k_*')\dd y
 \geq-\int_0^{m_z} A_z(y)(1-V'(z-y))_+\dd y .
\]
For $0<y<m_z$, the ratio $\rho$ of the means of $\e^{k_*}$ on
$[y,b_z]$ and $[0,y]$ satisfies $1\leq\rho\leq \e^{m_z-y/2}$
by Jensen's inequality. Writing $t=y/b_z$ gives
\[
 A_z(y)=t-\frac{t}{t+(1-t)\rho}
 \leq\frac{\sqrt\rho-1}{\sqrt\rho+1}\leq\frac{m_z-y/2}{4}.
\]
The first bound is the maximum over $0\leq t\leq1$.

From the width decomposition and $L_t(v)-v\leq 1-c_t$ we obtain $L(v)\leq v+1-c$, which inverts to $V(z)\geq z-(1-c)$ and, by convexity of $V$, yields $\int_{\mathrm{supp}(g)}(1-V')_+\dd z\leq 1-c$.
Also $g(z)\leq\e^{-(z-1+c)_+}$ implies
$\TV(g,e)\leq1-c$ by integrating the positive part of $g-e$.
Integrating the preceding estimate against $g(z)\leq1$ and applying
Fubini gives a loss bounded by
$(1-c)\int_0^r(r-y/2)\dd y/4=3r^2(1-c)/16$.

For $0\leq r\leq 3/5$, we also have $0\leq\mathcal J(k_*)\leq 2r^2/27$, because $m_z-k_*$ is a mixture of a point mass at $0$ and a uniform variable on $[0,m_z]$. With $\lambda=m_z/b_z$, its variance is
$m_z^2(\lambda/3-\lambda^2/4)\leq m_z^2/9$.
Apply $\e^x\leq1+x+2x^2/3$ for $|x|\leq3/5$ to
$k_*-\E k_*$, followed by $\log(1+x)\leq x$.
Replacing $g$ by $e$ in the $\mathcal J(k_*)$ integral therefore
costs at most $2r^2(1-c)/27$. In total,
\[
 B_g\geq\max\left\{0,B_e-(1-c)\tfrac{113}{432}r^2\right\}
     \geq cB_e-\tfrac{113}{432}r^2c(1-c).
\]
The second bound takes a convex combination with zero.
Combining~\eqref{prof:jensen-pt} with Proposition~\ref{prof:lem-chord} gives, for $0<R\le 3/5$,
\[
 \int_0^R\big(s_g(r)-c s_e(r)\big)\dd r
 \ge R c(1-c)\left(\frac4{125}-\frac{113}{1296}R^2\right)
 \ge \frac{11}{18000} R c(1-c),
\]
proving~\eqref{prof:surplus} and hence~\eqref{prof:A}.
\end{proof}

\subsection{The minimizers and the unique transition}
\begin{proof}[Proof of Theorem~\ref{prof:main}]
Equation \eqref{flowid} becomes
\[
 G(p;u,g)=\kappa pq(1-c)+2q^2\int_0^R s_g(r)\dd r .
\]
By the rectangle inequality and the estimate for $G(p;a,u)$ in Lemma~\ref{join},
\[
 G(p;a,b)\ge G(p;u,b)+\kappa p[K(q+p\log p)-q]h(a).
\]
Because $K=93/20$ makes the coefficient of $h(a)$ strictly positive for $p\le q$, any minimizing pair must satisfy $a=u$, while at the opposite endpoint $h(b)=1$ forces $b=e$ by the width representation.
For $R\leq 3/5$, applying Proposition~\ref{prof:lem-jensen} gives, with $y=h(b)$,
\[
 G(p;u,b)\ge (1-y)\kappa pq+y G(p;u,e)+\frac{11}{9000}pq\,y(1-y).
\]
The minimum is therefore attained only at $b=u$ or $b=e$, up to null sets.

For $R\geq3/5$, use the original chord bound $s_g(r)\geq c s_0(r)$,
where, with the notation of Proposition~\ref{integral},
\[
 s_0(r)=(1+r)S_0(d)
 =1+r-a_0-(1+r)\log(1+1/r)-(r^2-1)\mathcal L(r).
\]
At $R=3/5$, Proposition~\ref{integral} gives
\[
 \int_0^R s_0(r)\dd r\geq0.36(R-\log(1+R))
 >\kappa R/2,
\]
using $\log(1.6)<0.4701$ and $\gamma<0.5773$.
The derivative of the integrated difference is positive on
$[1/3,\infty)$ since $s_0(r)\geq r/[3(1+r)]\geq1/12>\kappa/2$.
establishing that $b=u$ is uniquely optimal for all $R\geq 3/5$.

For the exact branch $s_e=s_0+B_e$, the integrated difference
remains strictly increasing on $[1/3,\infty)$.
At the other end, $D_0(T_de)=\log(1+1/r)+(r-1)\mathcal L(r)$
has derivative $r[\mathcal L(r)-1/(1+r)]\geq0$ by Jensen
with limit $\gamma$ at $r=0$, which gives $s_0(r)\leq a_0 r$ and hence, for $R\leq 1/3$,
\[
 R^{-1}\int_0^R s_e(r)\dd r\leq a_0 R/2+2R^2/81<\kappa/2.
\]
This proves the unique crossing and all equality cases.
Finally $\mathcal L(r)=O(|\log r|)$ near zero, so the preceding
derivative formula gives $s_e(r)=a_0 r+O(r^2|\log r|)$ and the
stated asymptotics.
\end{proof}

For numerical evaluation of the Jensen gap, set $m=\min(r,z)$, $M=\max(r,z)$. Then
\[
 B_e(r)=\int_0^\infty\e^{-z}
 \left[\log\frac{\e^m(2+M-m)-2}{r+z}-\frac{rz}{r+z}\right]\dd z .
\]
Appendix~\ref{constants} gives the rigorous enclosure $0.3535145505<p_*<0.3535145506$ for $p_*=R_*/(1+R_*)$.

\section*{Acknowledgment}

OpenAI's ChatGPT was used to explore conjectures, develop and check arguments, prepare code and numerical tests, review references, and draft and edit the manuscript.


\appendix
\section{Elementary enclosures and an independent check of the threshold}\label{constants}

The proofs of Theorems~\ref{main}, \ref{modthm}, and~\ref{prof:main} are analytic and require only elementary rational inequalities and truncated series bounds that can be verified by hand. For convenience, these inequalities and an independent rigorous interval-arithmetic enclosure of the transition threshold $p_*$ are checked by the accompanying Python script \texttt{check\_srepi.py}, which uses outward-rounded integer arithmetic in units of $10^{-38}$ (no formal proof assistant is used).

\paragraph{Small constants.}
All decimals in inequalities denote exact rational numbers. We use the following enclosures for the tangent in Proposition~\ref{integral}.
\[
 \begin{aligned}
 0.5772156&<\gamma<0.5772157,\\
 0.6931471&<\log 2<0.6931472,\\
 1.156805&<\mathcal L(1/3)<1.156807 .
 \end{aligned}
\]
Take $n=512$ and $b=H_n-\log n-1/(2n)$, where $H_n$ is the harmonic sum. The signed Euler--Maclaurin remainder for the digamma function~\cite[Sec.~5.11]{DLMF} gives
\[
 b+\frac{1}{12n^2}-\frac{1}{120n^4}<\gamma<b+\frac{1}{12n^2}.
\]
Here $\log n=9\log2$. For $\log x$ use the first 60 terms of $2\sum_{j\ge0} z^{2j+1}/(2j+1)$, $z=(x-1)/(x+1)$, with error bounded by $2|z|^{121}/[121(1-z^2)]$. For $0<x\le1$ use
\[
 \mathcal L(x)=\e^x\left[-\gamma-\log x-\sum_{j=1}^{35}
 \frac{(-x)^j}{j\,j!}+\epsilon_x\right],\qquad
 |\epsilon_x|\le \frac{1}{36\cdot36!}
\]
by the exponential integral series~\cite[Sec.~6.6]{DLMF}. For $\e^x$, $|x|\le1$, the degree 35 Taylor remainder is at most $3/36!$. Checking the signs of $\log\beta-\beta^2(\e^{-\beta/2})^2$ at the endpoints with these same enclosures yields $1.69460092050<\beta_*<1.69460092051$ in Lemma~\ref{universalTV}, confirming that any universal coefficient in the linear distance bound is at least $d_*/(\gamma-1/2)>3.65614$. These bounds also check the logarithms used in Section~\ref{profile}, with $\log 3=-\log(1/3)$.

\begin{table}[!htb]
\centering
\small
\caption{Rigorous interval enclosures verified by \texttt{check\_srepi.py} and their roles in the paper.}\label{tab:constants}
\begin{tabular}{@{}lll@{}}
\toprule
Quantity & Rigorous enclosure & Used in \\
\midrule
$\gamma$ (Euler's constant) & $[0.5772156649,\;0.5772156650]$ & Thm.~\ref{main}, Prop.~\ref{integral} \\
$\log 2$ & $[0.6931471805,\;0.6931471806]$ & Lem.~\ref{arithmetic}, Prop.~\ref{integral} \\
$\mathcal{L}(1/3)$ & $[1.156805,\;1.156807]$ & Prop.~\ref{integral} \\
$F(1/4)$ and $F'(1/4)$ & $[0.361714,\;0.361715]$ and $[0.004570,\;0.004571]$ & Prop.~\ref{integral} \\
$\beta_*$ & $[1.69460092050,\;1.69460092051]$ & Lem.~\ref{universalTV} \\
$d_*/(\gamma-1/2)$ & $[3.65614235,\;3.65614236]$ & Thm.~\ref{main}, Lem.~\ref{universalTV} \\
$28/[25(2\gamma-1)]$ & $[7.25241439,\;7.25241440]$ & Thm.~\ref{main}, Prop.~\ref{improved} \\
$p_*=R_*/(1+R_*)$ & $[0.3535145505,\;0.3535145506]$ & Thm.~\ref{prof:main} \\
\bottomrule
\end{tabular}
\end{table}

\paragraph{Location of the transition.}
The qualitative proof of Theorem~\ref{prof:main} uses no quadrature. For a short independent check of the location, put $r=p/q$, $c_r=2(1-\e^{-r})$, $k(z)=r-z+2(1-\e^{-z})$. Before normalization and rescaling the plateau exponential has density $a_r(x)=\exp[-(x-r)_+]\ind_{x\ge0}$ of mass $1+r$. Splitting the convolution at $r$ and $2r$ gives
\[
 (a_r*a_r)(x)=
 \begin{cases}
 x&0\le x\le r,\\
 k(x-r)&r\le x\le2r,\\
 (x-2r+c_r)\exp[-(x-2r)]&x\ge2r.
 \end{cases}
\]
Integrating the first and third pieces against their logarithms gives
\begin{align*}
 \Delta(p)&=(1+r)^2[G(p;u,e)-\kappa pq]\\
 &=(1+r)^2\big(\tfrac12-\log(1+r)\big)+1+r+\tfrac{\kappa}{2}\\
 &\quad+\tfrac{r^2}2(\log r-\tfrac12)
 +(1+c_r)(\log c_r-1)+\mathcal L(c_r)+\int_0^r k(z)\log k(z)\dd z.
\end{align*}
For $0.54<r<0.55$, on $[0,r]$ one has $1/2<k<1$, $|k'|\le1$ and $|k^{(j)}|\le2$ for $2\le j\le4$. By the chain rule, $|(k\log k)^{(4)}|\le 16+48+24+16+2=106$, so the composite Simpson rule with $N=512$ equal subintervals incurs an error of at most $106 r^5/(180N^4)$. With the preceding series and outward rounding, the accompanying script gives
\begin{align*}
 -9\cdot10^{-12}&<\Delta(0.3535145505)<-7\cdot10^{-12},\\
 2\cdot10^{-11}&<\Delta(0.3535145506)<2.3\cdot10^{-11}.
\end{align*}
In particular $0.3535145505<p_*<0.3535145506$. The script \texttt{check\_srepi.py} uses integer interval endpoints with denominator $10^{38}$ throughout. Table~\ref{tab:constants} summarizes the main enclosures.

\bibliographystyle{abbrv}
\bibliography{Paper_I}

@article{BMReverse,
  author  = {Sergey G. Bobkov and Mokshay Madiman},
  title   = {Reverse {Brunn--Minkowski} and reverse entropy power inequalities for convex measures},
  journal = {Journal of Functional Analysis},
  volume  = {262},
  number  = {7},
  pages   = {3309--3339},
  year    = {2012},
  doi     = {10.1016/j.jfa.2012.01.011}
}

@article{BrascampLieb,
  author  = {Herm Jan Brascamp and Elliott H. Lieb},
  title   = {On extensions of the {Brunn--Minkowski} and {Pr\'ekopa--Leindler} theorems, including inequalities for log concave functions, and with an application to the diffusion equation},
  journal = {Journal of Functional Analysis},
  volume  = {22},
  number  = {4},
  pages   = {366--389},
  year    = {1976},
  doi     = {10.1016/0022-1236(76)90004-5}
}

@article{CoverZhang94,
  author  = {Thomas M. Cover and Zhen Zhang},
  title   = {On the maximum entropy of the sum of two dependent random variables},
  journal = {IEEE Transactions on Information Theory},
  volume  = {40},
  number  = {4},
  pages   = {1244--1246},
  year    = {1994},
  doi     = {10.1109/18.335945}
}

@misc{DLMF,
  author       = {{National Institute of Standards and Technology}},
  title        = {{NIST} Digital Library of Mathematical Functions},
  howpublished = {Sections 5.11 and 6.6, \url{https://dlmf.nist.gov/}}
}

@article{Efron,
  author  = {Bradley Efron},
  title   = {Increasing properties of {P\'olya} frequency function},
  journal = {Annals of Mathematical Statistics},
  volume  = {36},
  number  = {1},
  pages   = {272--279},
  year    = {1965},
  doi     = {10.1214/aoms/1177700288}
}

@misc{FuLi,
  author       = {Zhen Fu and Jiange Li},
  title        = {A reverse entropy power inequality for i.i.d.\ log-concave random variables},
  howpublished = {\href{https://arxiv.org/abs/2510.09206v4}{arXiv:2510.09206v4}},
  year         = {2025},
  note         = {Revised November 2026}
}

@misc{FuLiWeighted,
  author       = {Zhen Fu and Jiange Li},
  title        = {{R\'enyi} entropy increments of weighted log-concave sums and differences},
  howpublished = {\href{https://arxiv.org/abs/2612.29233}{arXiv:2612.29233}},
  year         = {2026}
}

@article{HSTV,
  author  = {Han Huang and Boaz A. Slomka and Tomasz Tkocz and Beatrice-Helen Vritsiou},
  title   = {Improved bounds for {Hadwiger}'s covering problem via thin-shell estimates},
  journal = {Journal of the European Mathematical Society},
  volume  = {24},
  number  = {4},
  pages   = {1431--1448},
  year    = {2022},
  doi     = {10.4171/JEMS/1132}
}

@misc{Han,
  author       = {Bang-Xian Han and Guoqing Zhan and Chiyu Zhou and Zhuo-Nan Zhu},
  title        = {Sharp {Rogers--Shephard} inequalities for {R\'enyi} entropy},
  howpublished = {\href{https://arxiv.org/abs/2610.15716}{arXiv:2610.15716}},
  year         = {2026}
}

@article{Li18,
  author  = {Jiange Li},
  title   = {{R\'enyi} entropy power inequality and a reverse},
  journal = {Studia Mathematica},
  volume  = {242},
  number  = {3},
  pages   = {303--319},
  year    = {2018},
  doi     = {10.4064/sm170521-5-8}
}

@article{MK,
  author  = {Mokshay Madiman and Ioannis Kontoyiannis},
  title   = {Entropy bounds on abelian groups and the {Ruzsa} divergence},
  journal = {IEEE Transactions on Information Theory},
  volume  = {64},
  number  = {1},
  pages   = {77--92},
  year    = {2018},
  doi     = {10.1109/TIT.2016.2620470}
}

@incollection{MMX,
  author    = {Mokshay Madiman and James Melbourne and Peng Xu},
  title     = {Forward and reverse entropy power inequalities in convex geometry},
  booktitle = {Convexity and Concentration},
  series    = {The IMA Volumes in Mathematics and its Applications},
  volume    = {161},
  pages     = {427--485},
  year      = {2017},
  publisher = {Springer},
  doi       = {10.1007/978-1-4939-7005-6_14}
}

@article{MNR,
  author  = {James Melbourne and Piotr Nayar and Cyril Roberto},
  title   = {Minimum entropy of a log-concave variable with fixed variance},
  journal = {Probability Theory and Related Fields},
  volume  = {194},
  number  = {3--4},
  pages   = {2173--2191},
  year    = {2026},
  doi     = {10.1007/s00440-025-01431-3}
}

@misc{Mergen26,
  author       = {G{\"o}khan Mergen},
  title        = {The sharp reverse entropy power inequality for real log-concave random variables},
  howpublished = {Agentic Information Theory, preprint},
  year         = {2026},
  month        = dec,
  note         = {\href{https://www.gokhanmergen.com/agentic-information-theory/papers/reverse-epi-log-concave-sharp-constant.pdf}{Public preview, pp.~1--8 and references}}
}

@misc{Mohammed,
  author       = {Nawaf Mohammed},
  title        = {When is the {Gini} loading more prudent? {Tail} structure and the ordering of the standard deviation and the {Gini} mean difference},
  howpublished = {\href{https://arxiv.org/abs/2601.12414v4}{arXiv:2601.12414v4}},
  year         = {2026}
}

@article{Park,
  author  = {Sangun Park},
  title   = {Information measure in terms of the hazard function and its estimate},
  journal = {Entropy},
  volume  = {23},
  number  = {3},
  pages   = {298},
  year    = {2021},
  doi     = {10.3390/e23030298}
}

@article{Prekopa,
  author  = {Andr{\'a}s Pr{\'e}kopa},
  title   = {On logarithmic concave measures and functions},
  journal = {Acta Scientiarum Mathematicarum (Szeged)},
  volume  = {34},
  pages   = {335--343},
  year    = {1973},
  url     = {https://acta.bibl.u-szeged.hu/14411/}
}

@article{Shannon48,
  author  = {Claude E. Shannon},
  title   = {A mathematical theory of communication},
  journal = {Bell System Technical Journal},
  volume  = {27},
  pages   = {379--423 and 623--656},
  year    = {1948},
  doi     = {10.1002/j.1538-7305.1948.tb01338.x}
}

@article{Stam59,
  author  = {A. J. Stam},
  title   = {Some inequalities satisfied by the quantities of information of {Fisher} and {Shannon}},
  journal = {Information and Control},
  volume  = {2},
  number  = {2},
  pages   = {101--112},
  year    = {1959},
  doi     = {10.1016/S0019-9958(59)90348-1}
}
\end{document}